\documentclass[11pt,reqno]{amsart}

\usepackage[T1]{fontenc}
\usepackage[utf8]{inputenc}
\usepackage{lmodern}
\usepackage{amsmath,amssymb,amsthm,mathtools}
\usepackage[a4paper,margin=1.15in]{geometry}
\usepackage{enumitem}
\usepackage{booktabs}
\usepackage{tikz}
\usepackage[colorlinks=true,linkcolor=magenta,citecolor=cyan,urlcolor=magenta]{hyperref}

\newtheorem{theorem}{Theorem}[section]
\newtheorem{proposition}[theorem]{Proposition}
\newtheorem{lemma}[theorem]{Lemma}
\newtheorem{corollary}[theorem]{Corollary}
\newtheorem{conjecture}[theorem]{Conjecture}
\theoremstyle{definition}

\newtheorem{question}[theorem]{Question}
\theoremstyle{remark}
\newtheorem{remark}[theorem]{Remark}

\numberwithin{equation}{section}

\newcommand{\Z}{\mathbb{Z}}
\newcommand{\R}{\mathbb{R}}

\newcommand{\PP}{\mathbb{P}}
\newcommand{\F}{\mathcal{F}}
\newcommand{\Oct}{\mathcal{O}}
\newcommand{\TT}{\mathcal{T}}
\newcommand{\Sg}{S_{\ge k}}
\newcommand{\ind}{\kappa}
\newcommand{\Prob}{\mathbf{P}}
\newcommand{\abs}[1]{\lvert #1\rvert}
\newcommand{\norm}[1]{\lVert #1\rVert}
\newcommand{\fl}[1]{\left\lfloor #1\right\rfloor}
\newcommand{\one}{\mathbf{1}}
\DeclareMathOperator{\area}{area}
\DeclareMathOperator{\cone}{cone}

\title[Farey fractions and two conjectures of Yang]{Farey fractions, triangular numbers, and two\\[0.2em] conjectures of Yang on random toric surfaces}

\author{Doan Quang Tien}
\address{Department of Mathematics, Mechanics, and Informatics, Vietnam National University, Hanoi University of Science, Vietnam}
\email{doanquangtien1416@gmail.com}

\subjclass[2020]{Primary 14M25, 11B57; Secondary 11P21, 14J17, 60C05}
\keywords{Toric surfaces, complete fans, self-intersection numbers, Farey fractions, index of a Farey fraction, random toric surfaces, thresholds}

\date{December 22, 2026}

\begin{document}
	
	\begin{abstract}
		For an integer $h\ge 1$ let $\Sigma_h$ be the complete fan in $\R^2$ whose rays are spanned by all primitive
		lattice vectors of sup-norm at most $h$. J.~Yang conjectured that the proportion of rays $\rho$ of $\Sigma_h$
		whose torus-invariant divisor satisfies $D_\rho^2\le -k$ tends to $2/T_k$ as $h\to\infty$, where
		$T_k=k(k+1)/2$ is the $k$-th triangular number. We prove this in a sharp form: the number of such rays is
		exactly eight times the number of primitive lattice points in an explicit triangle of area $h^2/T_k$, and it
		equals $48h^2/(\pi^2T_k)+O((h/k)\log h)$ uniformly in $k$. The proof rests on a dictionary:
		$\Sigma_h$ consists of eight copies of the Farey sequence of order $h$, and $-D_\rho^2$ is the index of a Farey
		fraction in the sense of Hall and Shiu. In this language the conjectured limit is a consequence of a theorem
		of Hall and Shiu from 2003, a connection that seems to have gone unnoticed. We then use the dictionary in
		both directions. On the toric side we prove Yang's second conjecture, on singularities of prescribed index of
		random toric surfaces, determine the limiting probability of smoothness inside both threshold windows of
		Yang's model, and show that the limit $2/T_k$ does not depend on the norm used to truncate the fan. On the
		arithmetic side we find that Hall and Shiu's identity for the sum of the Farey indices is Noether's formula
		for the surface $X(\Sigma_h)$, and we obtain a new exact identity: for $h\ge 2$ the fan $\Sigma_h$ has as many
		rays with $D_\rho^2=-1$ as rays with $D_\rho^2\le -3$.
	\end{abstract}
	
	\maketitle
	\tableofcontents
	\section{Introduction}
	
	\subsection{Random toric surfaces and two conjectures of Yang}
	
	A normal toric surface is determined by a rational fan in $\R^2$, and it is smooth exactly when every
	two-dimensional cone of the fan is spanned by a basis of $\Z^2$. In \cite{Yang} (see also the thesis
	\cite{YangThesis}) J.~Yang introduced a model of a \emph{random toric surface} in the spirit of the
	Erd\H{o}s--R\'enyi random graph. Throughout the paper
	\[
	\abs{(x,y)}=\max\{\abs{x},\abs{y}\}
	\]
	denotes the sup-norm on $\R^2$, a \emph{ray} is a half-line $\rho=\R_{\ge 0}u_\rho$ spanned by a primitive
	vector $u_\rho\in\Z^2$, and $\abs{\rho}:=\abs{u_\rho}$ is called the \emph{height} of $\rho$. For an integer
	$h\ge 1$ let $\mathcal R_h$ be the set of rays of height at most $h$. In Yang's model $T(h,p)$ each ray of
	$\mathcal R_h$ is chosen independently with probability $p$, and the chosen rays are completed to the unique
	maximal fan $\Sigma$ having exactly these rays; thus the two-dimensional cones of $\Sigma$ are the cones spanned
	by two chosen rays which are consecutive in the cyclic order and enclose an angle smaller than $\pi$. Writing
	$p=1-q$, and $f\prec g$ for $f(h)/g(h)\to 0$ as $h\to\infty$, the main result of \cite{Yang} is the following
	threshold theorem \cite[Theorem~1.1]{Yang}: if $q\prec 1/h^2$ or $1-q\prec 1/h^2$, then $X(\Sigma)$ is smooth with
	high probability; if $q\succ 1/h^2$ and $1-q\succ 1/h^2$, then $X(\Sigma)$ is singular with high probability; and
	if $q\succ 1/h^2$ and $1-q\succ 1/h$, then for every $k>1$ the surface $X(\Sigma)$ has, with high probability, a
	singular point of index at least $k$. Here the \emph{index} of the torus-fixed point corresponding to a cone
	spanned by $u,v$ is $\abs{\det(u,v)}$, and ``with high probability'' means with probability tending to $1$ as
	$h\to\infty$.
	
	The engine behind the dense regime is the \emph{complete fan} $\Sigma_h$, the fan whose set of rays is all of
	$\mathcal R_h$. It is smooth and complete \cite[Lemma~3.4]{Yang}. If $\rho$ is a ray of $\Sigma_h$ and
	$\rho^-,\rho^+$ are its two neighbours, there is a unique integer $\ind_h(\rho)\ge 1$ with
	\begin{equation}\label{eq:index-def}
		\ind_h(\rho)\,u_\rho=u_{\rho^-}+u_{\rho^+},
	\end{equation}
	and $-\ind_h(\rho)$ is the self-intersection number $D_\rho^2$ of the torus-invariant curve $D_\rho\subset
	X(\Sigma_h)$ \cite[\S10.4]{CLS}. Removing the single ray $\rho$ from $\Sigma_h$ (blowing down $D_\rho$) creates
	the cone spanned by $u_{\rho^-}$ and $u_{\rho^+}$, whose index is $\ind_h(\rho)$. Following Yang we call
	$\ind_h(\rho)$ the \emph{index} of $\rho$ and put
	\[
	S_k(h)=\{\rho\in\Sigma_h(1):\ \ind_h(\rho)=k\},\qquad \Sg(h)=\{\rho\in\Sigma_h(1):\ \ind_h(\rho)\ge k\},
	\]
	where $\Sigma_h(1)=\mathcal R_h$ is the set of rays of $\Sigma_h$. Yang proved that $\Sg(h)$ has positive lower
	density in $\Sigma_h(1)$ \cite[Corollary~4.2]{Yang} and, on the basis of computations for $h\le 5000$
	\cite[Fig.~5]{Yang}, proposed the following two conjectures.
	
	\begin{conjecture}[Yang {\cite[Conjecture~6.1]{Yang}}, {\cite[Conjecture~2.14]{YangThesis}}]\label{conj:1}
		For every integer $k>1$,
		\[
		\lim_{h\to\infty}\frac{\abs{\Sg(h)}}{\abs{\Sigma_h(1)}}=\frac{2}{T_k},
		\qquad\text{where } T_k=\frac{k(k+1)}2 \text{ is the $k$-th triangular number.}
		\]
	\end{conjecture}
	
	\begin{conjecture}[Yang {\cite[Conjecture~6.2]{Yang}}, {\cite[Conjecture~2.15]{YangThesis}}]\label{conj:2}
		Let $k>1$ and let $\Sigma$ be chosen with respect to $T(h,1-q)$. If $q\succ 1/h^2$ and $1-q\succ 1/h$, then with
		high probability $X(\Sigma)$ has a singularity of index exactly $k$. If instead $1-q\succ 1/h^2$, then with high
		probability $X(\Sigma)$ has a singularity of index at least $k$.
	\end{conjecture}
	
	The purpose of this paper is to prove both conjectures, in quantitative form, and to explain where the
	triangular numbers come from.
	
	\subsection{Main results}
	
	Let $\varphi$ be Euler's function and $\Phi(x)=\sum_{n\le x}\varphi(n)$. For $k\ge 2$ let
	\begin{equation}\label{eq:Delta}
		\Delta_k=\bigl\{(x,y)\in\R^2:\ x\le 1,\ \ x+y>1,\ \ x-ky\ge -1\bigr\},
	\end{equation}
	a triangle with vertices $(1,0)$, $(1,\tfrac2k)$ and $(\tfrac{k-1}{k+1},\tfrac2{k+1})$, from which the side on
	the line $x+y=1$ has been removed. Its base on the line $x=1$ has length $2/k$ and its height is $2/(k+1)$, so
	\[
	\area(\Delta_k)=\frac12\cdot\frac2k\cdot\frac2{k+1}=\frac1{T_k}.
	\]
	
	\begin{theorem}[Yang's Conjecture~\ref{conj:1}]\label{thm:A}
		Let $h\ge 1$ and $k\ge 2$ be integers.
		\begin{enumerate}[label=\textup{(\alph*)}]
			\item \emph{(Exact formula.)} If $k\le 2h-1$, then
			\[
			\abs{\Sg(h)}=8\cdot\#\bigl\{(m,n)\in h\Delta_k\cap\Z^2:\ \gcd(m,n)=1\bigr\},
			\]
			that is, $\abs{\Sg(h)}$ is eight times the number of primitive lattice points in a triangle of area $h^2/T_k$.
			Moreover $\abs{S_{\ge 2h}(h)}=4$ and $S_{\ge k}(h)=\emptyset$ for $k>2h$.
			\item \emph{(Asymptotic formula.)} Uniformly for $h\ge 1$ and $2\le k\le 2h$,
			\[
			\abs{\Sg(h)}=\frac{48}{\pi^2\,T_k}\,h^2+O\Bigl(\frac hk\log 2h\Bigr)=\frac{96}{\pi^2}\cdot\frac{h^2}{k(k+1)}+O\Bigl(\frac hk\log 2h\Bigr).
			\]
			\item \emph{(The limit.)} $\abs{\Sigma_h(1)}=8\Phi(h)=\dfrac{24}{\pi^2}h^2+O(h\log 2h)$, and hence, uniformly for
			$2\le k\le 2h$,
			\[
			\frac{\abs{\Sg(h)}}{\abs{\Sigma_h(1)}}=\frac2{T_k}+O\Bigl(\frac{\log 2h}{kh}\Bigr).
			\]
			In particular Conjecture~\textup{\ref{conj:1}} holds.
		\end{enumerate}
	\end{theorem}
	
	Thus the triangular number in Conjecture~\ref{conj:1} is the reciprocal of the area of the triangle
	$\Delta_k$, and $2/T_k$ is the ratio of the areas of $\Delta_k$ and of the triangle $\{x,y\le 1<x+y\}$ of area
	$\tfrac12$ which counts all rays.
	
	\begin{corollary}[Rays of exact index]\label{cor:exact}
		Uniformly for $h\ge 1$,
		\begin{align*}
			\abs{S_1(h)}&=\frac{8}{\pi^2}h^2+O(h\log 2h),\\
			\abs{S_k(h)}&=\frac{192}{\pi^2}\cdot\frac{h^2}{k(k+1)(k+2)}+O\Bigl(\frac hk\log 2h\Bigr)\qquad(2\le k\le 2h-1).
		\end{align*}
		Consequently
		\[
		\lim_{h\to\infty}\frac{\abs{S_k(h)}}{\abs{\Sigma_h(1)}}=
		\begin{cases}\dfrac13,& k=1,\\[2mm] \dfrac{8}{k(k+1)(k+2)}=\dfrac2{T_k}-\dfrac2{T_{k+1}},& k\ge 2,\end{cases}
		\]
		and in particular $S_k(h)$ has positive density in $\Sigma_h(1)$ for every $k\ge 1$.
	\end{corollary}
	
	For $k\ge 2$ the density of $S_k(h)$ is $\tfrac43$ times the reciprocal of the $k$-th tetrahedral number
	$k(k+1)(k+2)/6$.
	
	Our second theorem collects exact statements about the indices in $\Sigma_h$. Part~(a) is a sharp form of
	\cite[Proposition~4.3 and Remark~4.4]{Yang}, where the corresponding bounds are proved up to a factor
	$1-\epsilon(h)$ with $\epsilon(h)\to 0$.
	
	\begin{theorem}[Exact structure of the indices]\label{thm:B}
		Let $h\ge 1$ and let $\rho$ be a ray of $\Sigma_h$.
		\begin{enumerate}[label=\textup{(\alph*)}]
			\item $\ind_h(\rho)\in\bigl\{\fl{2h/\abs{\rho}}-1,\ \fl{2h/\abs{\rho}}\bigr\}$. Consequently, if $\rho\in S_k(h)$
			then $\dfrac{2h}{k+2}<\abs{\rho}\le\dfrac{2h}{k}$; every ray with $\abs{\rho}\le 2h/(k+1)$ lies in $\Sg(h)$, and
			no ray with $\abs{\rho}>2h/k$ does.
			\item $\ind_h(\rho)+1$ is the number of rays $\tau$ of $\Sigma_h$ with $\det(u_\tau,u_\rho)=1$. In other words,
			\[
			D_\rho^2=1-\tfrac12\,\#\bigl\{\tau\in\Sigma_h(1):\ \text{$u_\tau$ and $u_\rho$ form a basis of $\Z^2$}\bigr\}.
			\]
			\item $\displaystyle\sum_{\rho\in\Sigma_h(1)}\ind_h(\rho)=3\,\abs{\Sigma_h(1)}-12$.
			\item If $h\ge 2$, then $\abs{S_1(h)}=\abs{S_{\ge 3}(h)}$: the surface $X(\Sigma_h)$ has as many torus-invariant
			curves with $D_\rho^2=-1$ as torus-invariant curves with $D_\rho^2\le -3$. Equivalently,
			$$\abs{S_{\ge 2}(h)}+\abs{S_{\ge 3}(h)}=\abs{\Sigma_h(1)}.$$
		\end{enumerate}
	\end{theorem}
	
	Part~(d) explains a feature of Yang's table \cite[Fig.~5]{Yang}: in each row the first two entries add up to
	exactly $1$. In the limit it reads $2/T_2+2/T_3=1$.
	
	The next theorem describes how the rays of a given index are distributed in the plane, and makes precise the
	``concentric shells'' observed in \cite[\S6.3 and Fig.~6]{Yang}. For $k\ge 1$ and $0<\lambda\le 1$ put
	\begin{equation}\label{eq:psi}
		\psi_k(\lambda)=\min\bigl\{1,\ \max\{0,\ 2/\lambda-k\}\bigr\}.
	\end{equation}
	
	\begin{theorem}[Distribution of the index across heights]\label{thm:C}
		Uniformly for integers $h,k\ge 1$ and real numbers $0\le\alpha<\beta\le 1$,
		\[
		\#\bigl\{\rho\in\Sg(h):\ \alpha h<\abs{\rho}\le\beta h\bigr\}
		=\frac{24}{\pi^2}h^2\int_\alpha^\beta 2\lambda\,\psi_k(\lambda)\,d\lambda+O(h\log 2h).
		\]
		Equivalently: among the rays of relative height $\abs\rho/h\approx\lambda$, the index takes the value
		$\fl{2/\lambda}$ with asymptotic frequency $\{2/\lambda\}$ and the value $\fl{2/\lambda}-1$ with asymptotic
		frequency $1-\{2/\lambda\}$, where $\{\cdot\}$ denotes the fractional part.
	\end{theorem}
	
	We now turn to random toric surfaces. Since $S_k(h)$ has positive density, the first statement of
	Conjecture~\ref{conj:2} follows by the argument indicated by Yang; the second statement requires counting
	singular points which do not come from deleting a single ray, and we obtain it by refining the sparse-case
	argument of \cite{Yang}.
	
	\begin{theorem}[Yang's Conjecture~\ref{conj:2}]\label{thm:D}
		Fix an integer $k\ge 2$ and let $\Sigma$ be chosen with respect to $T(h,1-q)$, where $q=q(h)\in[0,1]$.
		\begin{enumerate}[label=\textup{(\roman*)}]
			\item If $q\succ 1/h^2$ and $1-q\succ 1/h$, then with high probability $X(\Sigma)$ has a singular point of index
			exactly $k$.
			\item If $q\succ 1/h^2$ and $1-q\succ 1/h^2$, then with high probability $X(\Sigma)$ has a singular point of index
			at least $k$.
		\end{enumerate}
	\end{theorem}
	
	In the second statement of Conjecture~\ref{conj:2} the hypothesis $q\succ1/h^2$ has to be kept, since for
	$q\prec1/h^2$ the surface is smooth with high probability; this is how we read the conjecture. For $k=2$,
	part~(ii) is the singular regime of \cite[Theorem~1.1]{Yang}.
	
	Yang remarks \cite[\S6.1]{Yang} that on the thresholds themselves, that is when $q$ or $1-q$ is proportional
	to $1/h^2$, numerical data suggest that the behaviour depends only on the limit of $qh^2$ or of $(1-q)h^2$.
	The following theorem confirms this and identifies the limits. The first one is governed by the density
	$\tfrac23=2/T_2$ of the rays of index at least $2$.
	
	\begin{theorem}[The two threshold windows]\label{thm:E}
		Let $\Sigma$ be chosen with respect to $T(h,1-q)$ and put $N_h=\abs{\Sigma_h(1)}$.
		\begin{enumerate}[label=\textup{(\roman*)}]
			\item For all $h\ge 1$ and $q\in[0,1]$,
			\[
			\Bigl|\Prob\bigl(X(\Sigma)\text{ is smooth}\bigr)-(1-q)^{\abs{S_{\ge 2}(h)}}\Bigr|\le N_h\,q^2 .
			\]
			Consequently, if $qh^2\to c\in[0,\infty)$, then
			\[
			\lim_{h\to\infty}\Prob\bigl(X(\Sigma)\text{ is smooth}\bigr)=e^{-16c/\pi^2}.
			\]
			\item For all $h\ge 1$ and $q\in[0,1]$, with $p=1-q$,
			\[
			\Bigl|\Prob\bigl(X(\Sigma)\text{ is smooth}\bigr)-\bigl(q^{N_h}+N_h\,p\,q^{N_h-1}\bigr)\Bigr|\le 28\,h^2p^2 .
			\]
			Consequently, if $(1-q)h^2\to c\in[0,\infty)$, then
			\[
			\lim_{h\to\infty}\Prob\bigl(X(\Sigma)\text{ is smooth}\bigr)=\Bigl(1+\frac{24c}{\pi^2}\Bigr)e^{-24c/\pi^2}.
			\]
		\end{enumerate}
	\end{theorem}
	
	For $c=0$ and $c\to\infty$ this recovers the smooth and singular regimes of \cite[Theorem~1.1]{Yang} near the
	two thresholds.
	
	Finally, Yang notes that the sup-norm could be replaced by any other norm \cite[\S2]{Yang}. For a norm
	$\norm{\cdot}$ on $\R^2$ and a real number $h$ let $\Sigma_h^{\norm{\cdot}}$ be the complete fan whose rays are
	spanned by the primitive vectors $u$ with $\norm u\le h$; define the index $\ind_h(\rho)$ by
	\eqref{eq:index-def} and the sets $S_k(h)$, $\Sg(h)$ as before.
	
	\begin{theorem}[Universality with respect to the norm]\label{thm:F}
		Let $\norm{\cdot}$ be an arbitrary norm on $\R^2$ with unit ball $K$, and let $h$ be large enough that
		$\pm(1,0),\pm(0,1),\pm(1,1),\pm(1,-1)$ have norm at most $h$.
		\begin{enumerate}[label=\textup{(\alph*)}]
			\item For every ray $\rho$ of $\Sigma_h^{\norm{\cdot}}$,
			\[
			\ind_h(\rho)+1=\#\bigl\{v\in\Z^2:\ \det(v,u_\rho)=1,\ \norm v\le h\bigr\}.
			\]
			\item For every fixed integer $k\ge 2$, as $h\to\infty$,
			\[
			\bigl|\Sigma_h^{\norm{\cdot}}(1)\bigr|=\frac{6\area(K)}{\pi^2}h^2+o(h^2),\qquad
			\abs{\Sg(h)}=\frac{12\area(K)}{\pi^2\,T_k}h^2+o(h^2),
			\]
			so that $\abs{\Sg(h)}/\abs{\Sigma_h^{\norm{\cdot}}(1)}\to 2/T_k$, and the densities of $S_1(h)$ and of $S_k(h)$,
			$k\ge 2$, are $\tfrac13$ and $8/(k(k+1)(k+2))$, for every norm.
		\end{enumerate}
	\end{theorem}
	
	Part~(b) uses, in addition to the elementary arguments of this paper, a theorem of Boca, Gologan and
	Zaharescu \cite{BGZ} on the index of Farey fractions in subintervals of $[0,1]$. That theorem is of a
	different nature: it requires information on the distribution of inverses modulo $q$ in short intervals, and
	its error term is $O(Q^{3/2+\epsilon})$.
	
	\subsection{The Farey dictionary and the relation to earlier work}\label{ss:earlier}
	
	Let $\F_Q$ denote the Farey sequence of order $Q$, the increasing sequence of reduced fractions in $[0,1]$
	with denominators at most $Q$. Hall and Shiu \cite{HS} defined the \emph{index} of a fraction $a/q\in\F_Q$
	with neighbours $a'/q'<a/q<a''/q''$ as the integer
	\[
	\nu_Q(a/q)=\frac{q'+q''}{q}=\frac{a'+a''}{a}.
	\]
	The primitive vectors $(q,a)$ with $0\le a\le q\le h$ are in bijection with $\F_h$ by $(q,a)\mapsto a/q$, and
	this bijection turns the angular order into the usual order of $[0,1]$. Hence the part of $\Sigma_h$ inside
	the octant $0\le y\le x$ is a copy of $\F_h$, the eight symmetries of the square produce eight copies which
	together make up $\Sigma_h$, and, by \eqref{eq:index-def}, the index of a ray is the index of the
	corresponding fraction (Proposition~\ref{prop:dict}). To our knowledge this identification of Yang's index with
	the Farey index of Hall and Shiu has not been recorded before; it is the starting point of everything in this
	paper.
	
	It is important to say clearly what is, and what is not, new once the dictionary is in place.
	
	\smallskip\noindent\emph{What was known.} Hall and Shiu proved \cite[Theorem~4]{HS} that the number
	$F(Q,k)$ of fractions of index $k$ in $\F_Q$ satisfies
	\[
	F(Q,k)=f_k\,\Phi(Q)+O\Bigl(k+\frac{Q}{k}\log Q\Bigr),\qquad f_1=\frac13,\quad f_k=\frac{8}{k(k+1)(k+2)}\ \ (k\ge 2),
	\]
	uniformly in $k$. Since $1-\sum_{j<k}f_j=2/T_k$, this theorem, transported through the dictionary, already
	implies the limit in Conjecture~\ref{conj:1} for each fixed $k$, as well as the limits in
	Corollary~\ref{cor:exact}. So the limiting statement of Conjecture~\ref{conj:1} is, in the language of Farey
	fractions, a consequence of a result published in 2003, sixteen years before \cite{Yang}; the conjecture
	appears to have remained open only because the two subjects had not been connected. Likewise
	Theorem~\ref{thm:B}(a) and the formula of Proposition~\ref{prop:index}(b) below are, in Farey language, contained
	in the introduction of \cite{HS}. In the work of Boca, Cobeli and Zaharescu \cite{BCZ} and of Boca, Gologan and
	Zaharescu \cite{BGZ} the index is expressed as $\nu_Q(\gamma_i)=\fl{(Q+q_{i-1})/q_i}$ in terms of consecutive
	denominators (a formula going back to Hall and Tenenbaum \cite{HT}), and the pairs $(q_{i-1}/Q,q_i/Q)$ are
	studied as points of the \emph{Farey triangle} $\TT=\{(x,y)\in(0,1]^2:x+y>1\}$; our triangle $\Delta_k$ is the
	union over $j\ge k$ of their regions $\TT_j=\{(x,y)\in\TT:\fl{(1+x)/y}=j\}$.
	
	\smallskip\noindent\emph{What is new here.} Besides the dictionary itself, the following results are, to the
	best of our knowledge, new.
	\begin{itemize}[leftmargin=2em]
		\item The uniform tail estimate of Theorem~\ref{thm:A}(b): it is an asymptotic formula as long as
		$k=o(h/\log h)$, whereas summing the estimates for $F(Q,j)$ is, as noted in \cite{HS}, useful only for
		$k^2<Q/\log Q$. The proof via the triangle $\Delta_k$ is short and self-contained. Theorem~\ref{thm:C} is of the
		same nature.
		\item The exact identity of Theorem~\ref{thm:B}(d), which in Farey language says that $\F_Q$ contains as many
		fractions of index $1$ as fractions of index at least $3$ (with the conventions of \cite{HS} at the endpoints).
		\item The toric interpretation of the arithmetic: $X(\Sigma_h)$ is obtained from $X(\Sigma_{h-1})$ by blowing up
		$8\varphi(h)$ torus-fixed points, and the identity $\sum_i\nu_Q(\gamma_i)=3\Phi(Q)-1$ of
		\cite[Theorem~1]{HS} is Noether's formula for $X(\Sigma_h)$ (Remark~\ref{rem:noether}).
		\item Theorems~\ref{thm:D} and~\ref{thm:E} on random toric surfaces: the proof of Conjecture~\ref{conj:2} and the
		limiting probability of smoothness in the threshold windows.
		\item Theorem~\ref{thm:F}: the chord formula for the index and the independence of all limiting densities from
		the norm.
	\end{itemize}
	
	In \cite[\S6.2]{Yang} it is asked whether the limit of the fans $\Sigma_h$ has an interpretation as a geometric
	object. The dictionary suggests an answer: read counterclockwise, the sequence of self-intersection numbers of
	the boundary curves of $X(\Sigma_h)$ is, octant by octant, an orbit segment of the Boca--Cobeli--Zaharescu map
	on the Farey triangle (Remark~\ref{rem:BCZ}), a map which Athreya and Cheung \cite{AC} identified with the
	first return map of the horocycle flow on $\mathrm{SL}_2(\R)/\mathrm{SL}_2(\Z)$ to a transversal.
	
	\subsection{Organisation and notation}
	Section~\ref{sec:prelim} collects elementary estimates and facts on Farey sequences. Section~\ref{sec:dict}
	establishes the dictionary and proves Theorem~\ref{thm:B}. Section~\ref{sec:count} proves
	Theorems~\ref{thm:A} and~\ref{thm:C} and Corollary~\ref{cor:exact}. Section~\ref{sec:random} treats random toric
	surfaces (Theorems~\ref{thm:D} and~\ref{thm:E}), and Section~\ref{sec:norms} arbitrary norms
	(Theorem~\ref{thm:F}). Section~\ref{sec:numerics} reports numerical checks and lists some questions.
	
	We write $\det(u,v)=u_1v_2-u_2v_1$ for $u=(u_1,u_2)$ and $v=(v_1,v_2)$; thus $\det(u,v)>0$ exactly when the
	counterclockwise angle from $u$ to $v$ lies in $(0,\pi)$. For a ray $\rho$ of a complete fan, $\rho^-$ and
	$\rho^+$ denote its clockwise and counterclockwise neighbours. The number of distinct prime factors of $n$ is
	$\omega(n)$, the number of divisors is $\tau(n)$, and $\mu$ is the M\"obius function. Implied constants are
	absolute unless dependence on parameters is indicated.
	
	\section*{Acknowledgements}
	The author would like to thank the University of Science, Vietnam National University, Hanoi, for providing a stimulating academic environment and the Vietnam Institute for Advanced Study in Mathematics (VIASM) for granting him access to invaluable research resources.
	
	The author is particularly grateful to Professor Hailong Dao, with whom he had the pleasure of working during a research program at VIASM. Many of the ideas in this paper grew out of their discussions and collaboration. During the same program, the author and Professor Dao also investigated probabilistic aspects of another classical problem in commutative algebra and algebraic geometry.
	
	\section*{AI disclosure}
	At various stages of this work, the author used AI tools, namely Google's Gemini Plus and DeepSeek (\url{https://chat.deepseek.com}), to explore the relevant literature and to perform and cross-check computations for specific examples.
	
	Interestingly, it was during an AI-assisted literature search on Farey fractions that the author first conceived the idea of using these fractions to compute the Castelnuovo--Mumford regularity of projective monomial curves associated with generalized arithmetic progressions (GAPs). This idea ultimately led to the derivation of an explicit general formula for the regularity of such curves. The author has carefully verified all mathematical arguments and computations presented in this paper and takes full responsibility for its entire content.

	\section{Preliminaries}\label{sec:prelim}
	
	\subsection{Arithmetic estimates}
	
	\begin{lemma}\label{lem:arith}
		\begin{enumerate}[label=\textup{(\alph*)}]
			\item For real $x\ge 1$ we have $\Phi(x)=\dfrac{3}{\pi^2}x^2+E(x)$ with $E(x)=O(x\log 2x)$. For $0\le x<1$ we have
			$\Phi(x)=0$, so that $\abs{E(x)}\le 1$.
			\item For real $x\ge 1$, $\displaystyle\sum_{n\le x}2^{\omega(n)}\le\sum_{n\le x}\tau(n)\le x(1+\log x)$.
			\item Let $n\ge 1$ and let $I$ be a set of $L\ge 0$ consecutive integers. Then
			\[
			\#\{m\in I:\ \gcd(m,n)=1\}=\frac{\varphi(n)}{n}L+\theta\,2^{\omega(n)}\qquad\text{with }\abs\theta\le 1 .
			\]
		\end{enumerate}
	\end{lemma}
	
	\begin{proof}
		(a) is classical, see \cite[\S18.5]{HW}: from $\varphi(n)=\sum_{d\mid n}\mu(d)n/d$ one gets
		\[
		\Phi(x)=\frac12\sum_{d\le x}\mu(d)\Bigl(\fl{\frac xd}^2+\fl{\frac xd}\Bigr)=\frac{x^2}{2}\sum_{d\le x}\frac{\mu(d)}{d^{2}}+O\Bigl(x\sum_{d\le x}\frac1d\Bigr),
		\]
		and $\sum_{d\ge 1}\mu(d)d^{-2}=6/\pi^2$. (b) follows from $2^{\omega(n)}\le\tau(n)$ and
		$\sum_{n\le x}\tau(n)=\sum_{d\le x}\fl{x/d}$. (c) By M\"obius inversion the left-hand side equals
		$\sum_{d\mid n}\mu(d)\,\#\{m\in I:d\mid m\}$, and a set of $L$ consecutive integers contains $L/d+\theta_d$
		multiples of $d$ with $\abs{\theta_d}<1$; there are $2^{\omega(n)}$ squarefree divisors $d$ of $n$, and
		$\sum_{d\mid n}\mu(d)/d=\varphi(n)/n$.
	\end{proof}
	
	\subsection{Farey sequences}
	
	For an integer $Q\ge 1$ let $\F_Q=\{a/q:\ 0\le a\le q\le Q,\ \gcd(a,q)=1\}$, ordered increasingly; it has
	$1+\Phi(Q)$ elements. The following facts are classical (see \cite[Chapter~III]{HW}, \cite{HT}, \cite{HS});
	we include the short proofs for completeness.
	
	\begin{lemma}\label{lem:farey}
		Let $Q\ge 1$.
		\begin{enumerate}[label=\textup{(\roman*)}]
			\item If $a'/q'<a/q$ are consecutive in $\F_Q$, then $aq'-a'q=1$ and $q+q'>Q$.
			\item Conversely, if $a'/q'<a/q$ are reduced fractions in $[0,1]$ with $q,q'\le Q$, $aq'-a'q=1$ and $q+q'>Q$,
			then they are consecutive in $\F_Q$.
			\item The map sending a pair $a'/q'<a/q$ of consecutive elements of $\F_Q$ to $(q',q)$ is a bijection onto
			\[
			P_Q=\{(m,n)\in\Z^2:\ 1\le m,n\le Q,\ m+n>Q,\ \gcd(m,n)=1\}.
			\]
			\item Let $a'/q'<a/q<a''/q''$ be consecutive in $\F_Q$, and let $\bar a$ be an integer with $a\bar a\equiv 1
			\pmod q$. Then $q'\equiv\bar a$ and $q''\equiv-\bar a\pmod q$, both $q'$ and $q''$ lie in $(Q-q,Q]$, and
			\[
			\nu_Q(a/q):=\frac{q'+q''}{q}=\frac{a'+a''}{a}=\fl{\frac{Q+q'}{q}}\in\Z .
			\]
		\end{enumerate}
	\end{lemma}
	
	\begin{proof}
		(i) is \cite[Theorems~28 and~30]{HW}. (ii) If $c/d$ lies strictly between $a'/q'$ and $a/q$, then
		$cq'-a'd\ge 1$ and $ad-cq\ge 1$, hence $d=d(aq'-a'q)=q(cq'-a'd)+q'(ad-cq)\ge q+q'>Q$; so no element of $\F_Q$
		lies strictly between them. (iii) By (i) the map takes values in $P_Q$. Given $(m,n)\in P_Q$, let $a$ be the
		unique integer with $1\le a\le n$ and $am\equiv 1\pmod n$, and put $a'=(am-1)/n$. Then $0\le a'<m$,
		$am-a'n=1$, so $a'/m<a/n$ are reduced fractions in $[0,1]$, consecutive in $\F_Q$ by (ii). Conversely, if
		$a'/m<a/n$ are consecutive, then $am-a'n=1$ by (i), which determines $a\in[1,n]$ and then $a'$. (iv) From
		$aq'-a'q=1$ and $a''q-aq''=1$ we get $aq'\equiv 1$ and $aq''\equiv -1\pmod q$. By (i), $q'>Q-q$ and $q''>Q-q$.
		Hence $q\mid q'+q''$, and $a'+a''=(aq'-1)/q+(aq''+1)/q=a(q'+q'')/q$. Finally $q''=\nu q-q'\in(Q-q,Q]$ gives
		$(Q+q')/q-1<\nu\le(Q+q')/q$.
	\end{proof}
	
	\section{The complete fan and the Farey sequence}\label{sec:dict}
	
	Let $\Oct=\{(x,y)\in\R^2:\ 0\le y\le x\}$ be the closed first octant and $\Oct^\circ$ its interior. Let $G\subset
	\mathrm{GL}_2(\Z)$ be the group of the eight signed permutation matrices; it is the symmetry group of the square
	$\{\abs u\le 1\}$, and the octants $g\Oct$, $g\in G$, cover the plane and overlap only along the coordinate axes
	and the diagonals.
	
	\begin{proposition}[The dictionary]\label{prop:dict}
		Let $h\ge 1$.
		\begin{enumerate}[label=\textup{(\alph*)}]
			\item Every $g\in G$ permutes the rays of $\Sigma_h$, preserves adjacency of rays, and satisfies
			$\ind_h(g\rho)=\ind_h(\rho)$.
			\item The map $a/q\mapsto\rho(a/q):=\R_{\ge 0}(q,a)$ is a bijection from $\F_h$ onto the set of rays of $\Sigma_h$
			contained in $\Oct$. It carries the order of $\F_h$ to the counterclockwise order, and consecutive fractions to
			adjacent rays.
			\item $\abs{\Sigma_h(1)}=8\,\Phi(h)$.
			\item If $\gamma\in\F_h$ and $0<\gamma<1$, then $\ind_h(\rho(\gamma))=\nu_h(\gamma)$. The four rays on the
			coordinate axes have index $2h$, and the four rays on the diagonals have index $2h-1$.
		\end{enumerate}
	\end{proposition}
	
	\begin{proof}
		(a) An element of $G$ is an automorphism of $\Z^2$ preserving the sup-norm. It therefore permutes the primitive
		vectors of height at most $h$, preserves or reverses their cyclic order, and preserves the linear relation
		\eqref{eq:index-def}.
		
		(b) A primitive vector in $\Oct$ of height at most $h$ is a vector $(q,a)$ with $0\le a\le q\le h$ and
		$\gcd(a,q)=1$, and conversely. On $\Oct$ the slope $a/q$ is an increasing function of the angle. Since $\Oct$ is
		a convex cone, two rays of $\Sigma_h$ in $\Oct$ with no ray of $\Sigma_h$ between them inside $\Oct$ are adjacent
		in $\Sigma_h$.
		
		(c) By (b) each open octant $g\Oct^\circ$ contains $\abs{\F_h}-2=\Phi(h)-1$ rays, and there are eight rays on the
		axes and diagonals.
		
		(d) Let $\gamma=a/q$ with $0<\gamma<1$ and let $a'/q'<a/q<a''/q''$ be consecutive in $\F_h$. By (b) the
		neighbours of $\rho(\gamma)$ are $\rho(a'/q')$ and $\rho(a''/q'')$, and
		$(q',a')+(q'',a'')=\nu_h(\gamma)\,(q,a)$ by Lemma~\ref{lem:farey}(iv). The successor of $0/1$ in $\F_h$ is $1/h$,
		so the counterclockwise neighbour of the ray through $(1,0)$ is the ray through $(h,1)$; applying the
		reflection $(x,y)\mapsto(x,-y)$, its clockwise neighbour is the ray through $(h,-1)$, and
		$(h,1)+(h,-1)=2h\,(1,0)$. The predecessor of $1/1$ in $\F_h$ is $(h-1)/h$, so the clockwise neighbour of the ray
		through $(1,1)$ is the ray through $(h,h-1)$; applying $(x,y)\mapsto(y,x)$, the other neighbour is the ray
		through $(h-1,h)$, and $(h,h-1)+(h-1,h)=(2h-1)(1,1)$. The remaining axis and diagonal rays are handled by (a).
	\end{proof}
	
	\begin{proposition}[Formulae for the index]\label{prop:index}
		Let $h\ge 2$ and let $\rho$ be a ray of $\Sigma_h$ contained in $\Oct^\circ$, with $u_\rho=(q,a)$; thus
		$2\le q\le h$, $1\le a<q$ and $\gcd(a,q)=1$. Let $x\in\{1,\dots,q-1\}$ be the inverse of $a$ modulo $q$, and write
		$h=tq+r$ with $t=\fl{h/q}$ and $0\le r<q$. Then:
		\begin{enumerate}[label=\textup{(\alph*)}]
			\item $\ind_h(\rho)+1=\#\{m\in\Z:\ \abs m\le h,\ m\equiv x\pmod q\}$;
			\item $\ind_h(\rho)=2t-1+\one[x\le r]+\one[x\ge q-r]$;
			\item $\ind_h(\rho)\in\{\fl{2h/q}-1,\fl{2h/q}\}$;
			\item the lattice points $v$ with $\det(v,u_\rho)=1$ are the points $v_m=(m,(ma-1)/q)$ with $m\equiv x\pmod q$;
			they are primitive and satisfy $\abs{v_m}=\abs m$. Hence $\ind_h(\rho)+1$ is the number of rays $\tau$ of
			$\Sigma_h$ with $\det(u_\tau,u_\rho)=1$.
		\end{enumerate}
	\end{proposition}
	
	\begin{proof}
		(a) Let $q',q''$ be the denominators of the neighbours of $a/q$ in $\F_h$. By Lemma~\ref{lem:farey}(iv), $q'$ is
		the largest integer $m\le h$ with $m\equiv x\pmod q$ and $-q''$ is the smallest integer $m\ge -h$ with
		$m\equiv x\pmod q$. The integers in $[-h,h]$ congruent to $x$ are therefore $-q'',-q''+q,\dots,q'$, and their
		number is $(q'+q'')/q+1=\nu_h(a/q)+1=\ind_h(\rho)+1$ by Proposition~\ref{prop:dict}(d).
		
		(b) The integers $m=x+jq$ in $[-h,h]$ are those with $\lceil(-h-x)/q\rceil\le j\le\fl{(h-x)/q}$, so by (a)
		\[
		\ind_h(\rho)=\fl{\frac{h-x}{q}}+\fl{\frac{h+x}{q}}=2t+\fl{\frac{r-x}{q}}+\fl{\frac{r+x}{q}},
		\]
		and $\fl{(r-x)/q}=-\one[x>r]$, $\fl{(r+x)/q}=\one[x\ge q-r]$ because $-q<r-x<q$ and $0<r+x<2q$.
		
		(c) We have $\fl{2h/q}=2t+\fl{2r/q}$. If $2r<q$, the conditions $x\le r$ and $x\ge q-r$ exclude each other, so
		$\ind_h(\rho)\in\{2t-1,2t\}$. If $2r\ge q$, at least one of them holds, so $\ind_h(\rho)\in\{2t,2t+1\}$.
		
		(d) Writing $v=(m,b)$, the equation $\det(v,u_\rho)=ma-bq=1$ is equivalent to $m\equiv x\pmod q$ and
		$b=(ma-1)/q$. Such a $v$ is primitive, and $m\neq 0$ since $q\ge 2$. If $m\ge 1$ then $0\le ma-1<mq$, so $0\le
		b<m$. If $m\le -1$ then $mq\le m(q-1)-1\le ma-1<0$, so $m\le b<0$. In both cases $\abs v=\abs m$, and the last
		statement follows from (a).
	\end{proof}
	
	In the language of Farey fractions, formula~(b) and the two-value property~(c) are stated in the introduction
	of \cite{HS}.
	
	\begin{proposition}[Blow-ups]\label{prop:blowup}
		Let $h\ge 2$ and let $\rho$ be a ray of $\Sigma_h$ of height $h$. Then $\ind_h(\rho)=1$, the neighbours
		$\rho^-,\rho^+$ of $\rho$ in $\Sigma_h$ have heights $a,b<h$ with $a+b=h$, and $\rho^-,\rho^+$ are adjacent rays
		of $\Sigma_{h-1}$. Consequently $\Sigma_h$ is obtained from $\Sigma_{h-1}$ by inserting, for each of $8\varphi(h)$
		two-dimensional cones $\cone(u,v)$ of $\Sigma_{h-1}$ with $\abs u+\abs v=h$, the ray spanned by $u+v$; and for a
		ray $\sigma$ of $\Sigma_{h-1}$,
		\begin{equation}\label{eq:increase}
			\ind_h(\sigma)=\ind_{h-1}(\sigma)+e(\sigma),
		\end{equation}
		where $e(\sigma)\in\{0,1,2\}$ is the number of rays of height $h$ adjacent to $\sigma$ in $\Sigma_h$.
	\end{proposition}
	
	\begin{proof}
		For $h\ge 2$ the rays of height $h$ are not on the axes or diagonals, so by Proposition~\ref{prop:dict}(a) we
		may assume $\rho\subset\Oct^\circ$ and $u_\rho=(h,a)$. Proposition~\ref{prop:index}(b) with $t=1$, $r=0$ gives
		$\ind_h(\rho)=1$, that is $u_\rho=u_{\rho^-}+u_{\rho^+}$. Both neighbours lie in $\Oct$, where the height is the
		first coordinate, so their heights $a,b$ satisfy $a+b=h$. In particular they are rays of $\Sigma_{h-1}$, and they
		are adjacent there, since the only ray of $\Sigma_h$ strictly between them is $\rho$. Two rays of height $h$ are
		never adjacent. Finally, if $\sigma^-,\sigma^+$ are the neighbours of $\sigma$ in $\Sigma_{h-1}$, each neighbour
		of $\sigma$ in $\Sigma_h$ is either $\sigma^{\pm}$ or the inserted ray spanned by $u_\sigma+u_{\sigma^\pm}$, and
		\eqref{eq:increase} follows from \eqref{eq:index-def}.
	\end{proof}
	
	In geometric terms, $X(\Sigma_h)\to X(\Sigma_{h-1})$ is the blow-up of $8\varphi(h)$ torus-fixed points, and
	$X(\Sigma_1)$ is the blow-up of $\PP^1\times\PP^1$ at its four torus-fixed points (see \cite[\S2.5]{Fulton} for
	the description of blow-ups of smooth toric surfaces in terms of fans).
	
	\begin{proof}[Proof of Theorem~\ref{thm:B}]
		(a) For rays in the open octants this is Proposition~\ref{prop:index}(c) together with
		Proposition~\ref{prop:dict}(a); the rays on the axes and diagonals have height $1$ and index $2h$ or $2h-1$ by
		Proposition~\ref{prop:dict}(d). If $\ind_h(\rho)=k$ then $\fl{2h/\abs\rho}\in\{k,k+1\}$, so $k\le
		2h/\abs\rho<k+2$. If $\abs\rho\le 2h/(k+1)$ then $\ind_h(\rho)\ge\fl{2h/\abs\rho}-1\ge k$, and if
		$\abs\rho>2h/k$ then $$\ind_h(\rho)\le\fl{2h/\abs\rho}\le k-1.$$
		
		(b) The number of rays $\tau$ with $\det(u_\tau,u_\rho)=1$ is invariant under $G$: for $g\in G$ we have
		$\det(gu,gv)=\pm\det(u,v)$, and $\tau\mapsto-\tau$ exchanges the rays with $\det(u_\tau,u_\rho)=1$ and those with
		$\det(u_\tau,u_\rho)=-1$. So for rays in the open octants the claim is Proposition~\ref{prop:index}(d). For
		$u_\rho=(1,0)$ the solutions of $\det(v,u_\rho)=1$ with $\abs v\le h$ are $v=(m,-1)$, $\abs m\le h$, in number
		$2h+1$; for $u_\rho=(1,1)$ they are $v=(m,m-1)$, $-h+1\le m\le h$, in number $2h$. The displayed formula for
		$D_\rho^2=-\ind_h(\rho)$ follows, because the rays $\tau$ for which $u_\tau,u_\rho$ form a basis are those with
		$\det(u_\tau,u_\rho)=\pm1$.
		
		(c) For $h=1$ the eight rays have indices $2,1,2,1,2,1,2,1$, with sum $12=3\cdot 8-12$. Let $h\ge 2$. By
		Proposition~\ref{prop:blowup} each ray of height $h$ has index $1$ and raises the index of each of its two
		neighbours by $1$, so $$\sum_\rho\ind_h(\rho)=\sum_\rho\ind_{h-1}(\rho)+3\bigl(\abs{\Sigma_h(1)}-\abs{\Sigma_{h-1}(1)}\bigr),$$
		and the claim follows by induction.
		
		(d) Put $D(h)=\abs{S_1(h)}-\abs{S_{\ge 3}(h)}$. The fan $\Sigma_2$ has four rays of index $4$ (axes), four of
		index $3$ (diagonals) and eight of index $1$ (height $2$), so $D(2)=0$. Let $h\ge 3$; we show $D(h)=D(h-1)$. Let
		$\rho$ be a ray of height $h$ and let $\tau,\omega$ be its neighbours, of heights $a,b$ with $a+b=h$
		(Proposition~\ref{prop:blowup}). Here $\gcd(a,b)=1$, because $a$ and $b$ are the denominators of two consecutive
		Farey fractions; as $h\ge 3$ we have $a\ne b$, and we name the neighbours so that $a>h/2>b$.
		
		\emph{Claim 1: $\ind_{h-1}(\omega)\ge 3$.} Indeed $b\le(h-1)/2$, so $\fl{2(h-1)/b}\ge 4$, and (a), applied to
		$\Sigma_{h-1}$, gives $\ind_{h-1}(\omega)\ge 3$.
		
		\emph{Claim 2: $\ind_{h-1}(\tau)\in\{1,2\}$, and if $\ind_{h-1}(\tau)=2$ then $\rho$ is the only ray of height $h$
			adjacent to $\tau$ in $\Sigma_h$.} Let $\tau'$ be the neighbour of $\tau$ in $\Sigma_{h-1}$ other than $\omega$,
		and let $a'\le h-1$ be its height. Since $a>h/2>1$, the ray $\tau$ lies in an open octant, and its two
		neighbours lie in the corresponding closed octant, on which the height is a linear function. Hence
		\eqref{eq:index-def} gives
		\[
		\ind_{h-1}(\tau)=\frac{b+a'}{a}\le\frac{(h-a)+(h-1)}{a}=\frac{2h-1}{a}-1<\frac{2(2h-1)}{h}-1<3 .
		\]
		If a second ray of height $h$ is adjacent to $\tau$, it is spanned by $u_\tau+u_{\tau'}$, so $a+a'=h$, $a'=b$ and
		$\ind_{h-1}(\tau)=2b/a<2$.
		
		Now we compare $D(h)$ with $D(h-1)$. The $n_h:=\abs{\Sigma_h(1)}-\abs{\Sigma_{h-1}(1)}$ new rays all have index
		$1$ and contribute $+n_h$. For an old ray $\sigma$ let
		$$\delta(\sigma)=\bigl(\one[\ind_h(\sigma)=1]-\one[\ind_h(\sigma)\ge 3]\bigr)-\bigl(\one[\ind_{h-1}(\sigma)=1]-\one[\ind_{h-1}(\sigma)\ge 3]\bigr)$$
		be its contribution to $D(h)-D(h-1)$, and recall \eqref{eq:increase}. If $\ind_{h-1}(\sigma)\ge 3$ or
		$e(\sigma)=0$, then $\delta(\sigma)=0$. If $\ind_{h-1}(\sigma)=1$, then $\delta(\sigma)=-1$ for $e(\sigma)=1$ and
		$\delta(\sigma)=-2$ for $e(\sigma)=2$. If $\ind_{h-1}(\sigma)=2$ and $e(\sigma)=1$, then $\delta(\sigma)=-1$. The
		remaining case $\ind_{h-1}(\sigma)=2$, $e(\sigma)=2$ does not occur: by Claim~1, $\sigma$ would be the neighbour of
		larger height of both adjacent new rays, contradicting Claim~2. Hence $\delta(\sigma)=-e(\sigma)$ whenever
		$\ind_{h-1}(\sigma)\le 2$, and
		\[
		\sum_{\sigma}\delta(\sigma)=-\#\bigl\{(\sigma,\rho):\ \abs\rho=h,\ \sigma\text{ adjacent to }\rho,\ \ind_{h-1}(\sigma)\le 2\bigr\}=-n_h,
		\]
		because by Claims~1 and~2 exactly one of the two neighbours of each new ray $\rho$ has
		$\ind_{h-1}\le 2$. Therefore $D(h)-D(h-1)=n_h-n_h=0$. The equivalent formulation follows from
		$\abs{S_1(h)}=\abs{\Sigma_h(1)}-\abs{S_{\ge 2}(h)}$.
	\end{proof}
	
	\begin{remark}[Noether's formula and the identity of Hall and Shiu]\label{rem:noether}
		For a smooth complete toric surface with $d$ rays $u_1,\dots,u_d$ and $u_{i-1}+u_{i+1}=a_iu_i$, the relation
		$\sum_i a_i=3d-12$ is a form of Noether's formula $12\chi(\mathcal O_X)=K_X^2+e(X)$; see \cite[\S\S2.5 and~4.3]{Fulton}
		and, for the closely related ``number $12$'' theorem about lattice polygons, \cite[\S8.1]{PRV}. Theorem~\ref{thm:B}(c)
		is this relation for $X(\Sigma_h)$, proved above directly. By Proposition~\ref{prop:dict} it is equivalent to
		\[
		\sum_{\gamma\in\F_h,\ 0<\gamma<1}\nu_h(\gamma)=\frac{3\cdot 8\Phi(h)-12-4\cdot 2h-4(2h-1)}{8}=3\Phi(h)-2h-1 ,
		\]
		which is the identity $\sum_{i}\nu(x_i)=3\Phi(h)-1$ of Hall and Shiu \cite[Theorem~1]{HS} (their sum includes
		the fraction $1/1$, to which they assign the index $2h$). Thus the first exact formula of \cite{HS} is
		Noether's formula for the toric surface $X(\Sigma_h)$.
	\end{remark}
	
	\begin{remark}[Two further translations]\label{rem:translations}
		(1) By Theorem~\ref{thm:B}(a) each ray takes either the ``upper value'' $\fl{2h/\abs\rho}$ or the ``lower
		value'' $\fl{2h/\abs\rho}-1$. Hall and Shiu's second exact formula \cite[Theorem~2]{HS} counts the fractions
		taking the lower value; translated by Proposition~\ref{prop:dict} (the four diagonal rays take the lower value,
		the four axis rays the upper one) it says that exactly
		\[
		8h(2h+1)-8\Phi(2h)-16\Phi(h)+12
		\]
		rays $\rho$ of $\Sigma_h$ satisfy $D_\rho^2=1-\fl{2h/\abs\rho}$, and all others satisfy $D_\rho^2=-\fl{2h/\abs\rho}$.
		The proportion of the former tends to $\tfrac{2\pi^2}{3}-6=0.5797\ldots$, in accordance with
		Theorem~\ref{thm:C}, since $\int_0^1 2\lambda\,(1-\{2/\lambda\})\,d\lambda=\tfrac{2\pi^2}3-6$.
		
		(2) The mean of $-D_\rho^2$ over the rays of $\Sigma_h$ tends to $3$ by Theorem~\ref{thm:B}(c), but the second
		moment is unbounded: by \cite[Theorem~3]{HS} and Proposition~\ref{prop:dict},
		\[
		\sum_{\rho\in\Sigma_h(1)}(D_\rho^2)^2=\frac{192}{\pi^2}h^2\Bigl(\log 2h-\frac{\zeta'(2)}{\zeta(2)}-\frac{17}8+2\gamma_0\Bigr)+O(h\log^2 h),
		\]
		where $\gamma_0$ is Euler's constant. This reflects the heavy tail $2/T_k\sim 4/k^2$ in Theorem~\ref{thm:A}.
	\end{remark}
	
	\begin{remark}[The Boca--Cobeli--Zaharescu map]\label{rem:BCZ}
		Let $\TT=\{(x,y)\in(0,1]^2:\ x+y>1\}$ and $T(x,y)=\bigl(y,\fl{\tfrac{1+x}{y}}y-x\bigr)$, the map introduced by
		Boca, Cobeli and Zaharescu (see \cite{BCZ,BGZ}). If $q_0,q_1,q_2,\dots$ are the denominators of the consecutive elements of $\F_h$, then
		$T(q_{i-1}/h,q_i/h)=(q_i/h,q_{i+1}/h)$ and $\nu_h(\gamma_i)=\fl{(h+q_{i-1})/q_i}$ by Lemma~\ref{lem:farey}(iv). By
		Proposition~\ref{prop:dict}, the sequence of the numbers $-D_\rho^2$, read counterclockwise through an octant of
		$\Sigma_h$, is therefore the itinerary of the point $(1/h,1)$ under $T$ with respect to the partition of $\TT$
		into the regions $\TT_k=\{\fl{(1+x)/y}=k\}$. The triangle $\Delta_k$ of \eqref{eq:Delta} is
		$\bigcup_{j\ge k}\TT_j$, and $\area(\TT_k)=1/T_k-1/T_{k+1}$ for $k\ge 2$.
	\end{remark}
	
	\section{Counting rays of large index}\label{sec:count}
	
	\begin{proposition}\label{prop:count}
		Let $h\ge 2$, $k\ge 1$ and $2\le n\le h$. The number of rays $\rho$ of $\Sigma_h$ with $\rho\subset\Oct^\circ$,
		$\abs\rho=n$ and $\ind_h(\rho)\ge k$ equals
		\[
		c_k(n;h):=\#\bigl\{m\in\Z:\ h-n<m\le h,\ \ m\ge kn-h,\ \ \gcd(m,n)=1\bigr\}.
		\]
		In particular this number is $\varphi(n)$ if $n\le 2h/(k+1)$, and $0$ if $n>2h/k$.
	\end{proposition}
	
	\begin{proof}
		By Proposition~\ref{prop:dict} the rays in question correspond to the fractions $a/n\in\F_h$ with $0<a/n<1$ and
		$\nu_h(a/n)\ge k$. By Lemma~\ref{lem:farey}(iii), sending $a/n$ to the denominator $m$ of its predecessor in
		$\F_h$ is a bijection from the fractions of $\F_h$ with denominator $n$ onto $\{m:\ h-n<m\le h,\ \gcd(m,n)=1\}$.
		By Lemma~\ref{lem:farey}(iv), $\nu_h(a/n)=\fl{(h+m)/n}$, which is at least $k$ if and only if $m\ge kn-h$. If
		$n\le 2h/(k+1)$ then $kn-h\le h-n$ and the condition $m\ge kn-h$ is void; if $n>2h/k$ it cannot be satisfied.
	\end{proof}
	
	\begin{proof}[Proof of Theorem~\ref{thm:A}]
		(a) By Theorem~\ref{thm:B}(a) a ray of height $q\ge 2$ has index at most $\fl{2h/q}\le h$, while the diagonal
		rays have index $2h-1$ and the axis rays have index $2h$ (Proposition~\ref{prop:dict}(d)). Hence $S_{\ge 2h}(h)$
		consists of the four axis rays, and $S_{\ge k}(h)=\emptyset$ for $k>2h$. Let now $2\le k\le 2h-1$. Then all eight
		rays on the axes and diagonals belong to $\Sg(h)$, and $c_k(1;h)=1$. By Propositions~\ref{prop:dict}(a)
		and~\ref{prop:count},
		\begin{align*}
			\abs{\Sg(h)}&=8+8\sum_{n=2}^{h}c_k(n;h)=8\sum_{n\ge 1}c_k(n;h)\\
			&=8\cdot\#\bigl\{(m,n)\in\Z^2:\ m\le h,\ m+n>h,\ m-kn\ge-h,\ \gcd(m,n)=1\bigr\};
		\end{align*}
		here the three inequalities force $1\le n\le 2h/k\le h$. The last set is the set of primitive lattice points of
		$h\Delta_k$.
		
		(b) Let first $2\le k\le 2h-1$, and put $B=2h/k\ge 1$. For $n\le B$ the integers $m$ with
		$\max\{h-n+1,kn-h\}\le m\le h$ form a set of $L_n=\min\{n,2h-kn+1\}$ consecutive integers, and
		$\abs{L_n-n\psi_k(n/h)}\le 1$, since $n\psi_k(n/h)=\min\{n,2h-kn\}$ for $n\le B$. By Lemma~\ref{lem:arith}(c),
		\[
		c_k(n;h)=\varphi(n)\,\psi_k(n/h)+O\bigl(2^{\omega(n)}\bigr)\qquad(1\le n\le B),
		\]
		while $c_k(n;h)=0=\psi_k(n/h)$ for $n>B$. Summing over $n$ and using Lemma~\ref{lem:arith}(b),
		\[
		\frac{\abs{\Sg(h)}}{8}=\sum_{n\le B}\varphi(n)\,g(n)+O(B\log 2B),\qquad g(y):=\psi_k(y/h).
		\]
		The function $g$ is continuous and non-increasing on $[0,B]$, with $g(0)=1$ and $g(B)=0$. By partial summation
		and Lemma~\ref{lem:arith}(a),
		\[
		\sum_{n\le B}\varphi(n)g(n)=\int_0^B g\,d\Phi=-\int_0^B\Phi(y)\,dg(y)
		=-\frac3{\pi^2}\int_0^By^2\,dg(y)-\int_0^BE(y)\,dg(y).
		\]
		The last integral is at most $\sup_{[0,B]}\abs E=O(B\log 2B)$ in absolute value, since $g$ has total variation
		$1$. Integrating by parts once more,
		\[
		-\frac3{\pi^2}\int_0^By^2\,dg(y)=\frac{6}{\pi^2}\int_0^By\,\psi_k(y/h)\,dy=\frac{6h^2}{\pi^2}\int_0^{2/k}\lambda\,\psi_k(\lambda)\,d\lambda ,
		\]
		and
		\begin{equation}\label{eq:integral}
			\int_0^{2/k}\lambda\,\psi_k(\lambda)\,d\lambda=\int_0^{\frac2{k+1}}\lambda\,d\lambda+\int_{\frac2{k+1}}^{\frac2k}(2-k\lambda)\,d\lambda
			=\frac{2}{(k+1)^2}+\frac{2}{k(k+1)^2}=\frac{2}{k(k+1)} .
		\end{equation}
		Hence $\abs{\Sg(h)}=96h^2/(\pi^2k(k+1))+O((h/k)\log 2h)$. For $k=2h$ the left-hand side is $4$ and the main term
		is bounded, so the formula holds trivially.
		
		(c) The count is Proposition~\ref{prop:dict}(c), the asymptotic formula is Lemma~\ref{lem:arith}(a), and the
		quotient follows from (b) because $\abs{\Sigma_h(1)}\gg h^2$.
	\end{proof}
	
	\begin{proof}[Proof of Corollary~\ref{cor:exact}]
		We have $\abs{S_1(h)}=\abs{\Sigma_h(1)}-\abs{S_{\ge 2}(h)},$ and $$\abs{S_k(h)}=\abs{\Sg(h)}-\abs{S_{\ge k+1}(h)},$$
		so the formulae follow from Theorem~\ref{thm:A}(b),(c) and $\frac1{k(k+1)}-\frac1{(k+1)(k+2)}=\frac{2}{k(k+1)(k+2)}$.
	\end{proof}
	
	\begin{proof}[Proof of Theorem~\ref{thm:C}]
		The eight rays of height $1$ contribute $O(1)$. For $k=1$ we have $\psi_1\equiv 1$ and $c_1(n;h)=\varphi(n)$.
		As in the proof of Theorem~\ref{thm:A}(b), now for all $k\ge 1$ and with the sum restricted to $\alpha
		h<n\le\beta h$, Proposition~\ref{prop:count} and Lemma~\ref{lem:arith} give
		\[
		\#\{\rho\in\Sg(h):\alpha h<\abs\rho\le\beta h\}=8\sum_{\alpha h<n\le\beta h}\varphi(n)\psi_k(n/h)+O(h\log 2h),
		\]
		and partial summation over $(\alpha h,\beta h]$ yields
		\begin{align*}
			\sum_{\alpha h<n\le\beta h}\varphi(n)\psi_k(n/h)&=\frac6{\pi^2}\int_{\alpha h}^{\beta h}y\,\psi_k(y/h)\,dy+O\bigl(\sup_{y\le h}\abs{E(y)}\bigr)\\
			&=\frac{3h^2}{\pi^2}\int_\alpha^\beta2\lambda\psi_k(\lambda)\,d\lambda+O(h\log 2h),
		\end{align*}
		because $y\mapsto\psi_k(y/h)$ is monotone with values in $[0,1]$. For the reformulation note that, with
		$c=2/\lambda$, $\psi_k(\lambda)=\min\{1,\max\{0,c-k\}\}$ equals $1$ for $k\le\fl c-1$, equals $\{c\}$ for
		$k=\fl c$, and equals $0$ for $k\ge\fl c+1$.
	\end{proof}
	
	\begin{remark}
		Proposition~\ref{prop:index}(a) gives a transparent reason for Theorem~\ref{thm:C}: $\ind_h(\rho)+1$ is the number
		of points of an arithmetic progression of difference $q=\abs\rho$ in an interval of length $2h$, and the
		position $x$ of the progression is equidistributed among the reduced residues as $\rho$ runs over the rays of
		height $q$. An interval of length $2h$ contains $\fl{2h/q}$ or $\fl{2h/q}+1$ points of such a progression, the
		latter with frequency $\{2h/q\}$.
	\end{remark}
	
	\section{Random toric surfaces}\label{sec:random}
	
	Throughout this section $\Sigma$ is chosen with respect to $T(h,1-q)$: each ray of $\Sigma_h$ is \emph{retained}
	independently with probability $1-q$ and \emph{removed} with probability $q$. The two-dimensional cones of
	$\Sigma$ are the cones $\cone(u,v)$ where $u,v$ span retained rays, the ray of $v$ is the first retained ray met
	when rotating counterclockwise from $u$, and $\det(u,v)>0$. The corresponding fixed point of $X(\Sigma)$ is
	smooth if $\det(u,v)=1$ and is a singular point of index $\det(u,v)$ otherwise. We write
	$N=N_h=\abs{\Sigma_h(1)}=8\Phi(h)$.
	
	\begin{lemma}\label{lem:lines}
		Let $\rho$ be a ray of $\Sigma_h$ and $d$ an integer. The number of rays $\tau$ of $\Sigma_h$ with
		$\det(u_\rho,u_\tau)=d$ is at most $2h/\abs\rho+1$.
	\end{lemma}
	
	\begin{proof}
		If $\det(u_\rho,v)=\det(u_\rho,v')=d$ for lattice points $v,v'$, then $v'-v=ju_\rho$ with $j\in\Z$, and
		$\abs j\abs\rho=\abs{v'-v}\le 2h$ if both have height at most $h$.
	\end{proof}
	
	\begin{proof}[Proof of Theorem~\ref{thm:D}\textup{(i)}]
		Number the rays of $\Sigma_h$ counterclockwise as $\rho_0,\dots,\rho_{N-1}$. Choose a residue class $c$ modulo
		$3$ such that the set 
		$$A=\{\rho_i\in S_k(h):\ 1\le i\le N-2,\ i\equiv c\pmod 3\}$$
		has at least
		$(\abs{S_k(h)}-2)/3$ elements. Any two rays of $A$ are at cyclic distance at least $3$, so the triples
		$\{\rho^-,\rho,\rho^+\}$, $\rho\in A$, are pairwise disjoint. For $\rho\in A$ let $\mathcal E_\rho$ be the event
		that $\rho^-$ and $\rho^+$ are retained and $\rho$ is removed. These events are independent and each has
		probability $q(1-q)^2$. On $\mathcal E_\rho$ the rays $\rho^-,\rho^+$ are consecutive retained rays and, by
		\eqref{eq:index-def},
		\[
		\det(u_{\rho^-},u_{\rho^+})=\det\bigl(u_{\rho^-},\,k\,u_\rho-u_{\rho^-}\bigr)=k\det(u_{\rho^-},u_\rho)=k,
		\]
		so $X(\Sigma)$ has a singular point of index exactly $k$. Hence
		\[
		\Prob\bigl(X(\Sigma)\text{ has no singular point of index }k\bigr)\le\bigl(1-q(1-q)^2\bigr)^{\abs A}\le\exp\bigl(-\abs A\,q(1-q)^2\bigr).
		\]
		By Corollary~\ref{cor:exact} there is $c_k>0$ with $\abs A\ge c_kh^2$ for all large $h$, and
		\begin{equation}\label{eq:minbound}
			h^2q(1-q)^2\ \ge\ \min\bigl\{\tfrac14h^2q,\ \tfrac12(h(1-q))^2\bigr\}
		\end{equation}
		(consider $q\le\frac12$ and $q>\frac12$ separately). Under the hypotheses the right-hand side tends to
		infinity.
	\end{proof}
	
	\begin{proof}[Proof of Theorem~\ref{thm:D}\textup{(ii)}]
		For a ray $\rho$ let $H(\rho)=\{\tau:\det(u_\rho,u_\tau)>0\}$ be the set of rays in the open half-plane
		counterclockwise from $\rho$, and $$B(\rho)=\{\tau:1\le\det(u_\rho,u_\tau)\le k-1\}\subset H(\rho).$$
		By central
		symmetry $\abs{H(\rho)}=N/2-1$, and if $\abs\rho>h/2$ then $\abs{B(\rho)}\le 4(k-1)$ by Lemma~\ref{lem:lines}. Let
		$\rho_1,\dots,\rho_s$ be the rays of height larger than $h/2$ whose angle lies in $[0,\pi)$, listed
		counterclockwise; then $s=\tfrac12(N_h-N_{\fl{h/2}})=4\Phi(h)-4\Phi(\fl{h/2})\ge h^2/2$ for large $h$, by
		Lemma~\ref{lem:arith}(a). For $1\le j\le s$ let $\mathcal F_j$ be the event that
		\begin{enumerate}[label=\textup{(\arabic*)}]
			\item $\rho_1,\dots,\rho_{j-1}$ are removed and $\rho_j$ is retained;
			\item all rays of $B(\rho_j)$ are removed;
			\item at least one ray of $H(\rho_j)\setminus B(\rho_j)$ is retained.
		\end{enumerate}
		The rays $\rho_1,\dots,\rho_{j-1}$ have angles smaller than that of $\rho_j$, so they do not belong to
		$H(\rho_j)$; hence the three conditions concern disjoint sets of rays and
		\[
		\Prob(\mathcal F_j)=q^{j-1}(1-q)\,q^{\abs{B(\rho_j)}}\bigl(1-q^{\abs{H(\rho_j)\setminus B(\rho_j)}}\bigr)\ \ge\ q^{j-1}(1-q)\,q^{4(k-1)}\bigl(1-q^{N/2-4k}\bigr).
		\]
		(we assume $h$ so large that $N/2>4k$). The events $\mathcal F_j$ are pairwise disjoint. On $\mathcal F_j$, let $\tau$ be the first retained ray met when
		rotating counterclockwise from $\rho_j$. By (3), $\tau\in H(\rho_j)$, so $\cone(u_{\rho_j},u_\tau)$ is a cone of
		$\Sigma$; by (2), $\tau\notin B(\rho_j)$, so its index $\det(u_{\rho_j},u_\tau)$ is at least $k$. Therefore
		\begin{equation}\label{eq:sparsebound}
			\Prob\bigl(X(\Sigma)\text{ has a singular point of index}\ge k\bigr)\ \ge\ \sum_{j=1}^s\Prob(\mathcal F_j)\ \ge\ (1-q^s)\,q^{4(k-1)}\bigl(1-q^{N/2-4k}\bigr).
		\end{equation}
		Let now $q\succ1/h^2$ and $1-q\succ1/h^2$. For those $h$ with $1-q\ge h^{-1/2}$, the proof of part~(i) and
		\eqref{eq:minbound} show that the probability of having no singular point of index exactly $k$ is at most
		$\exp(-c_k\min\{h^2q/4,h/2\})$. For those $h$ with $1-q<h^{-1/2}$ we use \eqref{eq:sparsebound}: then
		$$q^{4(k-1)}\ge(1-h^{-1/2})^{4(k-1)}\to1,$$while $q^s\le e^{-(1-q)s}\le e^{-(1-q)h^2/2}\to0$ and similarly
		$q^{N/2-4k}\to0$. In both cases the probability of a singular point of index at least $k$ tends to $1$.
	\end{proof}
	
	\begin{proof}[Proof of Theorem~\ref{thm:E}]
		(i) Let $\mathcal A$ be the event that no two adjacent rays of $\Sigma_h$ are both removed. There are $N$ pairs
		of adjacent rays, so $\Prob(\mathcal A^c)\le Nq^2$. On $\mathcal A$, two consecutive retained rays are either
		adjacent in $\Sigma_h$, and then they span a smooth cone, or they are the two neighbours $\rho^-,\rho^+$ of a
		removed ray $\rho$, and then they span a cone of index $\det(u_{\rho^-},u_{\rho^+})=\ind_h(\rho)$ as in the proof
		of Theorem~\ref{thm:D}(i). Hence, on $\mathcal A$, the surface $X(\Sigma)$ is smooth if and only if the event
		$\mathcal B$ occurs that no ray of $S_{\ge2}(h)$ is removed. Since $\Prob(\mathcal B)=(1-q)^{\abs{S_{\ge2}(h)}}$,
		\[
		\bigl|\Prob(X(\Sigma)\text{ smooth})-(1-q)^{\abs{S_{\ge2}(h)}}\bigr|\le\Prob(\mathcal A^c)\le Nq^2 .
		\]
		If $qh^2\to c$, then $Nq^2\to0$, and $\abs{S_{\ge2}(h)}=\tfrac{16}{\pi^2}h^2+O(h\log 2h)$ by
		Theorem~\ref{thm:A}(b), so $$(1-q)^{\abs{S_{\ge2}(h)}}=\exp\bigl(-q\abs{S_{\ge2}(h)}(1+O(q))\bigr)\to e^{-16c/\pi^2}.$$
		
		(ii) Let $J$ be the number of retained rays; it has the binomial distribution with parameters $N$ and $p$. If
		$J\le1$, the fan $\Sigma$ has no two-dimensional cone and $X(\Sigma)$ is smooth. Let $\mathcal E$ be the event
		that there are two distinct retained rays $\tau,\tau'$ with $\abs{\det(u_\tau,u_{\tau'})}\le1$. For a given ray
		$\tau$ there is one ray $\tau'$ with $\det(u_\tau,u_{\tau'})=0$, namely $-\tau$, and by Lemma~\ref{lem:lines} at
		most $2(2h/\abs\tau+1)$ rays with $\det(u_\tau,u_{\tau'})=\pm1$. As there are at most $8\varphi(n)$ rays of height
		$n$, the number of unordered pairs $\{\tau,\tau'\}$ in question is at most
		\[
		\frac12\sum_{n\le h}8\varphi(n)\Bigl(\frac{4h}{n}+3\Bigr)\le16h^2+12\Phi(h)\le28h^2,
		\]
		and so $\Prob(\mathcal E)\le28h^2p^2$. Suppose that $J\ge2$ and that $\mathcal E$ does not occur. Then no two
		retained rays are opposite, so there are two consecutive retained rays enclosing an angle smaller than $\pi$
		(for $J=2$ because the two rays are not opposite, for $J\ge3$ because the $J$ angular gaps add up to $2\pi$);
		they span a cone of $\Sigma$ of index at least $2$, and $X(\Sigma)$ is singular. Therefore
		\[
		\bigl|\Prob(X(\Sigma)\text{ smooth})-\Prob(J\le1)\bigr|\le\Prob(\mathcal E)\le28h^2p^2,
		\qquad\Prob(J\le1)=q^N+Npq^{N-1}.
		\]
		If $ph^2\to c$, then $Np\to24c/\pi^2=:\mu$ by Theorem~\ref{thm:A}(c), $h^2p^2\to0$, and
		$$q^N+Npq^{N-1}\to(1+\mu)e^{-\mu}.$$
	\end{proof}
	
	\begin{remark}
		Theorem~\ref{thm:E}(i) shows more than the limit in the window: whenever $q\prec1/h$, the probability of
		smoothness is $(1-q)^{\abs{S_{\ge2}(h)}}+o(1)=\exp\bigl(-\tfrac{16}{\pi^2}qh^2(1+o(1))\bigr)+o(1)$. The constant
		$16/\pi^2$ is $\tfrac23\cdot\tfrac{24}{\pi^2}$: blowing down a curve with $D_\rho^2=-1$ does not create a
		singularity, and exactly one third of the rays are of this kind in the limit.
	\end{remark}
	
	\section{Arbitrary norms}\label{sec:norms}
	
	Let $\norm{\cdot}$ be a norm on $\R^2$ with unit ball $K$. For real $h>0$ let $\mathcal R_h$ be the set of rays
	spanned by primitive vectors $u$ with $\norm u\le h$, and assume $h\ge h_0$, where $h_0$ is the largest of the
	norms of $(1,0),(0,1),(1,1),(1,-1)$. Then every angular gap between cyclically consecutive rays of $\mathcal
	R_h$ is at most $\pi/4$, so the rays of $\mathcal R_h$ are the rays of a complete fan
	$\Sigma_h=\Sigma_h^{\norm\cdot}$.
	
	\begin{lemma}[Smoothness and the chord formula]\label{lem:chord}
		Let $h\ge h_0$ and let $\rho$ be a ray of $\Sigma_h$ with $u=u_\rho$. Then
		$\det(u_{\rho^-},u)=\det(u,u_{\rho^+})=1$, and
		\[
		\ind_h(\rho)+1=\#\{v\in\Z^2:\ \det(v,u)=1,\ \norm v\le h\}.
		\]
	\end{lemma}
	
	\begin{proof}
		\emph{Smoothness.} This is the argument of \cite[Lemma~3.4]{Yang}. Let $u^-=u_{\rho^-}$; then $D:=\det(u^-,u)>0$.
		If $D\ge2$, the closed triangle with vertices $0,u^-,u$ has area $D/2\ge1$ and therefore, by Pick's theorem,
		contains a lattice point $w$ different from its vertices. Since $u^-$ and $u$ are primitive, $w=\alpha
		u^-+\beta u$ with $\alpha,\beta>0$ and $\alpha+\beta\le1$. Then $\norm w\le h$ by convexity, and the primitive
		vector on the ray of $w$ spans a ray of $\mathcal R_h$ strictly between $\rho^-$ and $\rho$, a contradiction. So
		$D=1$, and similarly $\det(u,u_{\rho^+})=1$.
		
		\emph{Chord formula.} The lattice points on the line $\ell=\{v:\det(v,u)=1\}$ are $v_0+ju$, $j\in\Z$, for a
		fixed solution $v_0$. Let $J=\{j\in\Z:\norm{v_0+ju}\le h\}$. By convexity of $hK$ this is a finite set of
		consecutive integers, and it is non-empty because $u^-\in\ell$. Every $v_0+ju$ with $j\in J$ is primitive, hence
		spans a ray of $\mathcal R_h$, lying in the open half-plane $\{v:\det(v,u)>0\}$ clockwise from $u$. For $j<j'$
		we have $\det(v_0+ju,v_0+j'u)=j'-j>0$, so within this half-plane $v_0+j'u$ lies counterclockwise from $v_0+ju$,
		that is, closer to $u$. As $\rho^-$ is the ray of $\mathcal R_h$ nearest to $\rho$ on the clockwise side, we get
		$u^-=v_0+j_{\max}u$ with $j_{\max}=\max J$. On the other side, $\det(-u_{\rho^+},u)=1$ and
		$\norm{-u_{\rho^+}}\le h$, so $-u_{\rho^+}=v_0+j'u$ with $j'\in J$; the vectors $-(v_0+ju)$, $j\in J$, span rays of
		$\mathcal R_h$ in the half-plane counterclockwise from $u$, and $-(v_0+j'u)$ lies counterclockwise from
		$-(v_0+ju)$ when $j<j'$. Hence $u_{\rho^+}=-(v_0+j_{\min}u)$ with $j_{\min}=\min J$, and
		\[
		u_{\rho^-}+u_{\rho^+}=(j_{\max}-j_{\min})\,u,\qquad\ind_h(\rho)=j_{\max}-j_{\min}=\abs J-1. \qedhere
		\]
	\end{proof}
	
	This proves Theorem~\ref{thm:F}(a), and gives a second proof of Theorem~\ref{thm:B}(b). For part~(b) we need the
	following input. As in \cite{HS,BGZ} we write $\gamma_1<\dots<\gamma_{N(Q)}$ for the elements of
	$\F_Q\cap(0,1]$, where $N(Q)=\Phi(Q)$.
	
	\begin{theorem}[Boca--Gologan--Zaharescu {\cite[Theorem~1.3]{BGZ}}]\label{thm:BGZ}
		For every integer $k\ge1$, every $t\in(0,1]$ and every $\epsilon>0$,
		\[
		\#\bigl\{i:\ \gamma_i\le t,\ \nu_Q(\gamma_i)=k\bigr\}=t\,f_k\,N(Q)+O_\epsilon\bigl(Q^{3/2+\epsilon}/k\bigr),
		\]
		where $f_1=\tfrac13$ and $f_k=8/(k(k+1)(k+2))$ for $k\ge2$.
	\end{theorem}
	
	In \cite{BGZ} the fractions of index $k$ are split into those for which $k$ is the lower and those for which it
	is the upper value, with densities $l_k$ and $u_k$; the statement above is the sum of the two formulae, and
	$l_k+u_k=f_k$.
	
	\begin{corollary}\label{cor:local}
		Fix $k\ge2$ and $0\le\alpha<\beta\le1$. As $Q\to\infty$,
		\[
		G_k(Q;\alpha,\beta):=\#\bigl\{\gamma\in\F_Q:\ \alpha<\gamma\le\beta,\ \nu_Q(\gamma)\ge k\bigr\}=(\beta-\alpha)\,\frac2{T_k}\cdot\frac{3}{\pi^2}Q^2+o(Q^2),
		\]
		and $\#\{\gamma\in\F_Q:\alpha<\gamma\le\beta\}=(\beta-\alpha)\dfrac3{\pi^2}Q^2+O(Q\log 2Q)$.
	\end{corollary}
	
	\begin{proof}
		For each $q$ the number of $a$ with $\alpha q<a\le\beta q$ and $\gcd(a,q)=1$ is $(\beta-\alpha)\varphi(q)+O(2^{\omega(q)})$
		by Lemma~\ref{lem:arith}(c); summing over $q\le Q$ gives the second formula. The first follows by subtracting
		from it the formulae of Theorem~\ref{thm:BGZ} for the indices $1,\dots,k-1$ (at $t=\beta$ and, if $\alpha>0$, at
		$t=\alpha$), since $1-\sum_{j<k}f_j=2/T_k$.
	\end{proof}
	
	\begin{proof}[Proof of Theorem~\ref{thm:F}\textup{(b)}]
		\emph{Reduction to an octant.} For $g\in G$, the norm $\norm{\cdot}_g:=\norm{g\,\cdot}$ has unit ball $g^{-1}K$,
		and $g$ maps the fan $\Sigma_h^{\norm\cdot_g}$ onto $\Sigma_h^{\norm\cdot}$, preserving adjacency and indices.
		Hence the rays of $\Sigma_h^{\norm\cdot}$ in the octant $g\Oct$ with index at least $k$ correspond to the rays of
		$\Sigma_h^{\norm\cdot_g}$ in $\Oct$ with index at least $k$. As the eight octants cover the plane and at most
		eight rays lie on their boundaries, it suffices to prove, for an arbitrary norm $\norm\cdot$ and with
		$w(t):=\norm{(1,t)}$,
		\begin{align}
			\#\{\rho\in\mathcal R_h:\ \rho\subset\Oct\}&=\frac3{\pi^2}\Bigl(\int_0^1\frac{dt}{w(t)^2}\Bigr)h^2+o(h^2),\label{eq:oct1}\\
			\#\{\rho\in\mathcal R_h:\ \rho\subset\Oct,\ \ind_h(\rho)\ge k\}&=\frac2{T_k}\cdot\frac3{\pi^2}\Bigl(\int_0^1\frac{dt}{w(t)^2}\Bigr)h^2+o(h^2).\label{eq:oct2}
		\end{align}
		Indeed, $\area(K\cap\Oct)=\int_0^1\int_0^{1/w(t)}x\,dx\,dt=\tfrac12\int_0^1w(t)^{-2}dt$, and summing over the
		eight octants gives the formulae of Theorem~\ref{thm:F}(b).
		
		\emph{Comparison with Farey fractions.} The function $w$ is positive, convex and Lipschitz on $\R$:
		$\abs{w(t)-w(t')}\le\Lambda\abs{t-t'}$ with $\Lambda=\norm{(0,1)}$. A primitive vector in $\Oct$ has the form
		$u=(q,a)$ with $a/q\in\F_q$, and $\norm u=q\,w(a/q)$. Let $u=(q,a)$ with $q\ge2$ span a ray of $\mathcal R_h$,
		and let $x$ be the inverse of $a$ modulo $q$. As in Proposition~\ref{prop:index}(d), the lattice points on the
		line $\det(v,u)=1$ are the points $v_m=(m,(ma-1)/q)=m\,(1,\tfrac aq-\tfrac1{mq})$ with $m\equiv x\pmod q$, $m\ne0$,
		so that
		\[
		\bigl|\norm{v_m}-\abs m\,w(a/q)\bigr|=\abs m\,\bigl|w\bigl(\tfrac aq-\tfrac1{mq}\bigr)-w\bigl(\tfrac aq\bigr)\bigr|\le\frac\Lambda q\le\Lambda .
		\]
		For real $X$ let $c(u;X)=\#\{m\in\Z:\ m\equiv x\pmod q,\ \abs m\le X\}$ (so $c(u;X)=0$ for $X<0$), a
		non-decreasing function of $X$ with $c(u;X)=c(u;\fl X)$ for $X\ge0$. By Lemma~\ref{lem:chord},
		\begin{equation}\label{eq:sandwich}
			c\Bigl(u;\frac{h-\Lambda}{w(a/q)}\Bigr)\ \le\ \ind_h(\rho)+1\ \le\ c\Bigl(u;\frac{h+\Lambda}{w(a/q)}\Bigr),
		\end{equation}
		and by Proposition~\ref{prop:index}(a), for every integer $Q\ge q$,
		\begin{equation}\label{eq:cfarey}
			c(u;Q)=\nu_Q(a/q)+1 .
		\end{equation}
		
		\emph{Sandwich.} Fix an integer $M\ge1$, let $I_j=(\tfrac{j-1}M,\tfrac jM]$ for $1\le j\le M$, and let $w_j^-$ and
		$w_j^+$ be the minimum and the maximum of $w$ on the closure of $I_j$. Let $U_j$ be the number of rays
		$\rho\subset\Oct$ of $\mathcal R_h$ with $u_\rho=(q,a)$, $q\ge2$, $a/q\in I_j$ and $\ind_h(\rho)\ge k$.
		
		\emph{Upper bound.} For such a ray, $q=\norm u/w(a/q)\le h/w_j^-$, and by \eqref{eq:sandwich},
		$$c(u;(h+\Lambda)/w_j^-)\ge k+1.$$
		Put $Q_j^+=\fl{(h+\Lambda)/w_j^-}\ge q$. Then $a/q\in\F_{Q_j^+}\cap I_j$ and
		$\nu_{Q_j^+}(a/q)\ge k$ by \eqref{eq:cfarey}. Hence 
		$$U_j\le G_k\bigl(Q_j^+;\tfrac{j-1}M,\tfrac jM\bigr).$$
		
		\emph{Lower bound.} Let $h>\Lambda$ and $Q_j^-=\fl{(h-\Lambda)/w_j^+}$. If $a/q\in\F_{Q_j^-}\cap I_j$ with $q\ge2$
		and $\nu_{Q_j^-}(a/q)\ge k$, then $u=(q,a)$ satisfies $\norm u=q\,w(a/q)\le Q_j^-w_j^+\le h$, so it spans a ray
		of $\mathcal R_h$, and by \eqref{eq:sandwich} and \eqref{eq:cfarey}
		\[
		\ind_h(\rho)+1\ge c\Bigl(u;\frac{h-\Lambda}{w(a/q)}\Bigr)\ge c(u;Q_j^-)=\nu_{Q_j^-}(a/q)+1\ge k+1 .
		\]
		Hence $U_j\ge G_k\bigl(Q_j^-;\tfrac{j-1}M,\tfrac jM\bigr)-1$.
		
		\emph{Conclusion.} For fixed $M$, Corollary~\ref{cor:local} and $Q_j^\pm=h/w_j^\mp+O(1)$ give
		\[
		\frac2{T_k}\cdot\frac3{\pi^2}\cdot\frac1M\sum_{j=1}^M\frac1{(w_j^+)^2}\ \le\ \liminf_{h\to\infty}\frac1{h^2}\sum_{j=1}^MU_j\ \le\ \limsup_{h\to\infty}\frac1{h^2}\sum_{j=1}^MU_j\ \le\ \frac2{T_k}\cdot\frac3{\pi^2}\cdot\frac1M\sum_{j=1}^M\frac1{(w_j^-)^2}.
		\]
		The outer terms are lower and upper Darboux sums of the continuous function $w^{-2}$ and both tend to
		$\int_0^1w(t)^{-2}dt$ as $M\to\infty$. Since $\sum_jU_j$ differs by at most $2$ from the left-hand side of
		\eqref{eq:oct2}, this proves \eqref{eq:oct2}. The proof of \eqref{eq:oct1} is the same, with the second formula
		of Corollary~\ref{cor:local} in place of the first and without the condition on the index: the rays
		$\rho\subset\Oct$ with $a/q\in I_j$ are sandwiched between $\F_{\fl{h/w_j^+}}\cap I_j$ and
		$\F_{\fl{h/w_j^-}}\cap I_j$.
	\end{proof}
	
	\begin{remark}\label{rem:norms}
		(1) If the implied constant in Theorem~\ref{thm:BGZ} is independent of $t$, as the notation $O_\epsilon$ in
		\cite{BGZ} indicates, the argument above with $M=\lceil h^{1/4}\rceil$ yields the quantitative form
		$$\abs{\Sg(h)}/\abs{\Sigma_h^{\norm\cdot}(1)}=2/T_k+O_{k,\epsilon,\norm\cdot}(h^{-1/4+\epsilon}).$$
		We have not tried
		to optimise this.
		
		(2) For the $\ell^1$-norm $\abs x+\abs y$ no analytic input is needed: the unimodular map $(x,y)\mapsto(x+y,y)$
		sends the primitive vectors of the first quadrant with $x+y\le h$ onto the primitive vectors $(q,a)$ with
		$0\le a\le q\le h$, so $\Sigma_h^{\ell^1}$ consists of \emph{four} copies of $\F_h$ and has $4\Phi(h)$ rays. The results of
		Sections~\ref{sec:dict} and~\ref{sec:count} carry over, with the factor $8$ replaced by $4$ and with obvious
		changes for the four rays on the axes (which have index $2h-2$).
		
		(3) In the octant $\Oct$ the rays of $\Sigma_h^{\norm\cdot}$ correspond to the fractions $a/q$ with $q\,w(a/q)\le
		h$. Sequences of this kind were studied by Panti \cite{Panti} under the name \emph{weighted Farey sequences};
		he determined the distribution of their gaps. Theorem~\ref{thm:F} shows that the index, in contrast, does not
		see the weight $w$ at all.
	\end{remark}
	
	\section{Numerical checks and questions}\label{sec:numerics}
	
	\subsection{Numerical checks}
	The main statements of this paper were checked against direct computation, using short Python scripts. The fan $\Sigma_h$ was generated by
	sorting the primitive vectors by angle, and the indices were computed from \eqref{eq:index-def}; independently,
	the Farey sequence $\F_h$ was generated by the recurrence of Lemma~\ref{lem:farey}(iv). The two computations agree
	for all $h\le30$ (Proposition~\ref{prop:dict}), the exact formula of Theorem~\ref{thm:A}(a) was confirmed for all
	$h\le100$ and all $2\le k\le2h-1$, and Theorem~\ref{thm:B}(d) for all $2\le h\le600$. The ratios
	$\abs{\Sg(h)}/\abs{\Sigma_h(1)}$ computed in this way reproduce every entry of Yang's table
	\cite[Fig.~5]{Yang} ($h=10,50,100,500,1000,5000$ and $2\le k\le7$). Table~\ref{tab:counts} lists some exact values.
	
	\begin{table}[ht]
		\centering\small
		\begin{tabular}{rrrrrrr}
			\toprule
			$h$ & $\abs{\Sigma_h(1)}$ & $\abs{S_{\ge2}(h)}$ & $\abs{S_{\ge3}(h)}$ & $\abs{S_{\ge4}(h)}$ & $\abs{S_{\ge5}(h)}$ & $\abs{S_{\ge6}(h)}$\\
			\midrule
			$10$ & $256$ & $176$ & $80$ & $48$ & $32$ & $32$\\
			$100$ & $24352$ & $16256$ & $8096$ & $4864$ & $3232$ & $2336$\\
			$1000$ & $2433536$ & $1622400$ & $811136$ & $486656$ & $324480$ & $231824$\\
			$10000$ & $243179888$ & $162119856$ & $81060032$ & $48636000$ & $32424032$ & $23160080$\\
			\midrule
			\multicolumn{2}{r}{$48h^2/(\pi^2T_k)$, $h=10^4$:} & $162113893.8$ & $81056946.9$ & $48634168.1$ & $32422778.8$ & $23159127.7$\\
			\multicolumn{2}{r}{ratio at $h=10^4$:} & $0.66667$ & $0.33333$ & $0.20000$ & $0.13333$ & $0.09524$\\
			\multicolumn{2}{r}{$2/T_k$:} & $0.66667$ & $0.33333$ & $0.20000$ & $0.13333$ & $0.09524$\\
			\bottomrule
		\end{tabular}
		\medskip
		\caption{Exact numbers of rays of index at least $k$ in $\Sigma_h$. In every row
			$\abs{S_{\ge2}(h)}+\abs{S_{\ge3}(h)}=\abs{\Sigma_h(1)}$, in accordance with Theorem~\ref{thm:B}(d).}\label{tab:counts}
	\end{table}
	
	For Theorem~\ref{thm:F} we computed the fans $\Sigma_h^{\norm\cdot}$ for seven norms (the sup-norm, the $\ell^1$,
	$\ell^2$ and $\ell^4$ norms, the norms $\sqrt{x^2+xy+3y^2}$ and $\sqrt{2x^2-2xy+\pi y^2}$, and the polygonal norm
	$\max\{\abs x,\abs y,\abs{x+\sqrt2y}/1.7\}$). The chord formula of Lemma~\ref{lem:chord} and the relation
	$\sum_\rho\ind_h(\rho)=3\abs{\Sigma_h(1)}-12$ hold in all cases tested ($h=6,11,17$), and at $h=1600$ the proportions of rays
	of index at least $k$ differ from $2/T_k$ by at most $2.1\cdot10^{-4}$ for $2\le k\le7$ and all seven norms.
	For Theorem~\ref{thm:E}, a simulation with $40000$ samples at $h=100$ gave the frequencies
	$0.449,\ 0.198,\ 0.039$ of smooth surfaces for $q=c/h^2$ with $c=\tfrac12,1,2$ (limits
	$0.445,\ 0.198,\ 0.039$), and $0.654,\ 0.300,\ 0.045$ for $1-q=c/h^2$ (limits $0.657,\ 0.302,\ 0.045$).
	
	Figure~\ref{fig:triangle} shows the triangles $\Delta_k$ inside the Farey triangle, and Figure~\ref{fig:sigma7}
	the indices of the rays of $\Sigma_7$ in the first quadrant.
	
	\begin{figure}[ht]
		\centering
		\begin{tikzpicture}[scale=6.2]
			\fill[gray!8] (0,1)--(1,1)--(1,0)--cycle;
			\fill[gray!25] (1,0)--(1,2/3)--(1/2,1/2)--cycle;
			\draw[->] (-0.05,0)--(1.12,0) node[right] {$x=m/h$};
			\draw[->] (0,-0.05)--(0,1.12) node[above] {$y=n/h$};
			\draw[thick] (0,1)--(1,1)--(1,0);
			\draw[thick,dashed] (0,1)--(1,0);
			\draw (1,1)--(1/3,2/3);
			\draw (1,2/3)--(1/2,1/2);
			\draw (1,1/2)--(3/5,2/5);
			\draw (1,2/5)--(2/3,1/3);
			\draw (1,1/3)--(5/7,2/7);
			\draw (1,2/7)--(3/4,1/4);
			\node at (0.47,0.86) {$\TT_1$};
			\node at (0.74,0.72) {$\TT_2$};
			\node at (0.82,0.555) {$\TT_3$};
			\node at (0.87,0.43) {\small$\TT_4$};
			\node at (0.905,0.35) {\footnotesize$\TT_5$};
			\node[left] at (0,1) {$1$};
			\node[below] at (1,0) {$1$};
			\node[right] at (1,1) {\small$x-2y=-1$};
			\node[right] at (1,2/3) {\small$x-3y=-1$};
			\node[right] at (1,1/2) {\small$x-4y=-1$};
			\node[right] at (1,2/5) {\small$x-5y=-1$};
			\node[below left] at (0.42,0.5) {\small$x+y=1$};
			\fill (1/3,2/3) circle (0.006);
			\fill (1/2,1/2) circle (0.006);
			\fill (3/5,2/5) circle (0.006);
			\fill (2/3,1/3) circle (0.006);
		\end{tikzpicture}
		\caption{The Farey triangle $\TT$ (area $\tfrac12$) and the regions $\TT_k$ on which the index equals $k$. The
			triangle $\Delta_k=\bigcup_{j\ge k}\TT_j$ lies below the line $x-ky=-1$ and has area $1/T_k$; $\Delta_3$ is shaded
			darker. By Theorem~\ref{thm:A}(a), $\abs{\Sg(h)}$ is eight times the number of primitive lattice points
			$(m,n)$ of $h\Delta_k$.}\label{fig:triangle}
	\end{figure}
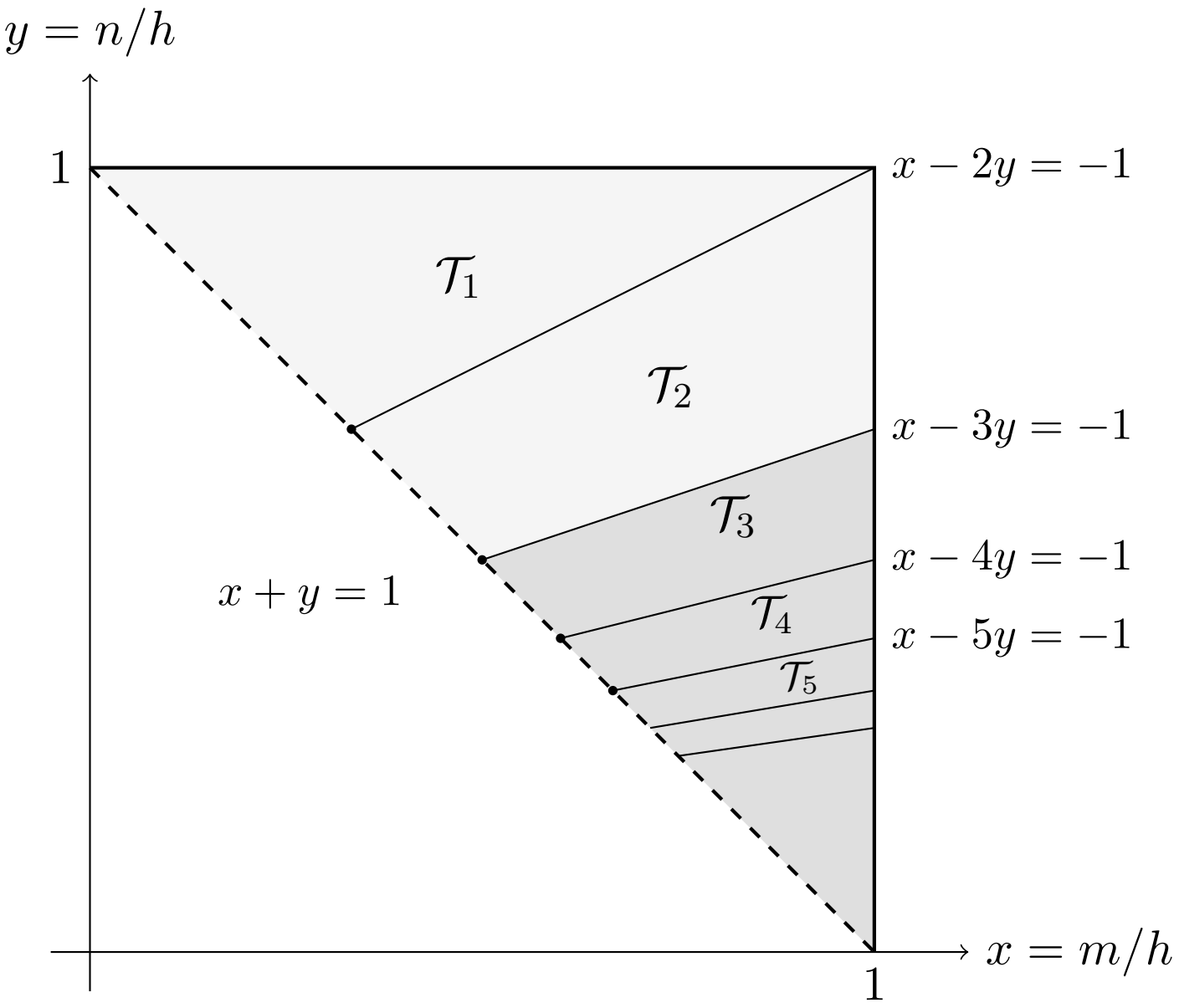
	
	\begin{figure}[ht]
		\centering
		\begin{tikzpicture}[scale=1.05,
			idx1/.style={font=\footnotesize,fill=white,inner sep=1.2pt},
			idx2/.style={font=\footnotesize,circle,draw,fill=white,inner sep=0.6pt},
			idx3/.style={font=\footnotesize\bfseries,rectangle,draw,fill=white,inner sep=1.4pt},
			idx4/.style={font=\footnotesize\bfseries,rectangle,draw,fill=gray!25,inner sep=1.4pt},
			idx5/.style={font=\footnotesize\bfseries,rectangle,draw,fill=gray!55,inner sep=1.4pt}]
			\draw[gray!40,very thin] (0,0) grid (7,7);
			\draw[->] (0,0)--(7.7,0);
			\draw[->] (0,0)--(0,7.7);
			\foreach \s in {7, 4.6667, 3.5}{
				\draw[dashed,thick] (\s,0)--(\s,\s)--(0,\s);
			}
			\node[below] at (7,0) {\small$h$};
			\node[below] at (4.6667,0) {\small$\tfrac{2h}{3}$};
			\node[below] at (3.5,0) {\small$\tfrac{2h}{4}$};
			\node[idx5] at (0,1) {14};
			\node[idx5] at (1,0) {14};
			\node[idx5] at (1,1) {13};
			\node[idx5] at (1,2) {7};
			\node[idx4] at (1,3) {4};
			\node[idx3] at (1,4) {3};
			\node[idx2] at (1,5) {2};
			\node[idx2] at (1,6) {2};
			\node[idx1] at (1,7) {1};
			\node[idx5] at (2,1) {7};
			\node[idx4] at (2,3) {4};
			\node[idx2] at (2,5) {2};
			\node[idx1] at (2,7) {1};
			\node[idx4] at (3,1) {4};
			\node[idx4] at (3,2) {4};
			\node[idx3] at (3,4) {3};
			\node[idx2] at (3,5) {2};
			\node[idx1] at (3,7) {1};
			\node[idx3] at (4,1) {3};
			\node[idx3] at (4,3) {3};
			\node[idx2] at (4,5) {2};
			\node[idx1] at (4,7) {1};
			\node[idx2] at (5,1) {2};
			\node[idx2] at (5,2) {2};
			\node[idx2] at (5,3) {2};
			\node[idx2] at (5,4) {2};
			\node[idx2] at (5,6) {2};
			\node[idx1] at (5,7) {1};
			\node[idx2] at (6,1) {2};
			\node[idx2] at (6,5) {2};
			\node[idx1] at (6,7) {1};
			\node[idx1] at (7,1) {1};
			\node[idx1] at (7,2) {1};
			\node[idx1] at (7,3) {1};
			\node[idx1] at (7,4) {1};
			\node[idx1] at (7,5) {1};
			\node[idx1] at (7,6) {1};
		\end{tikzpicture}
		\caption{The primitive vectors of height at most $h=7$ in the first quadrant, labelled by the index
			$\ind_7(\rho)=-D_\rho^2$ of their rays (plain: $1$; circled: $2$; boxed: $3$; shaded boxes: $4$ and more). By
			Theorem~\ref{thm:B}(a), all rays with $\abs\rho>h/2$ have index $1$, $2$ or $3$, all rays with $\abs\rho>2h/3$ have
			index $1$ or $2$, and all rays with $\abs\rho\le 2h/3$ have index at least $2$.}\label{fig:sigma7}
	\end{figure}
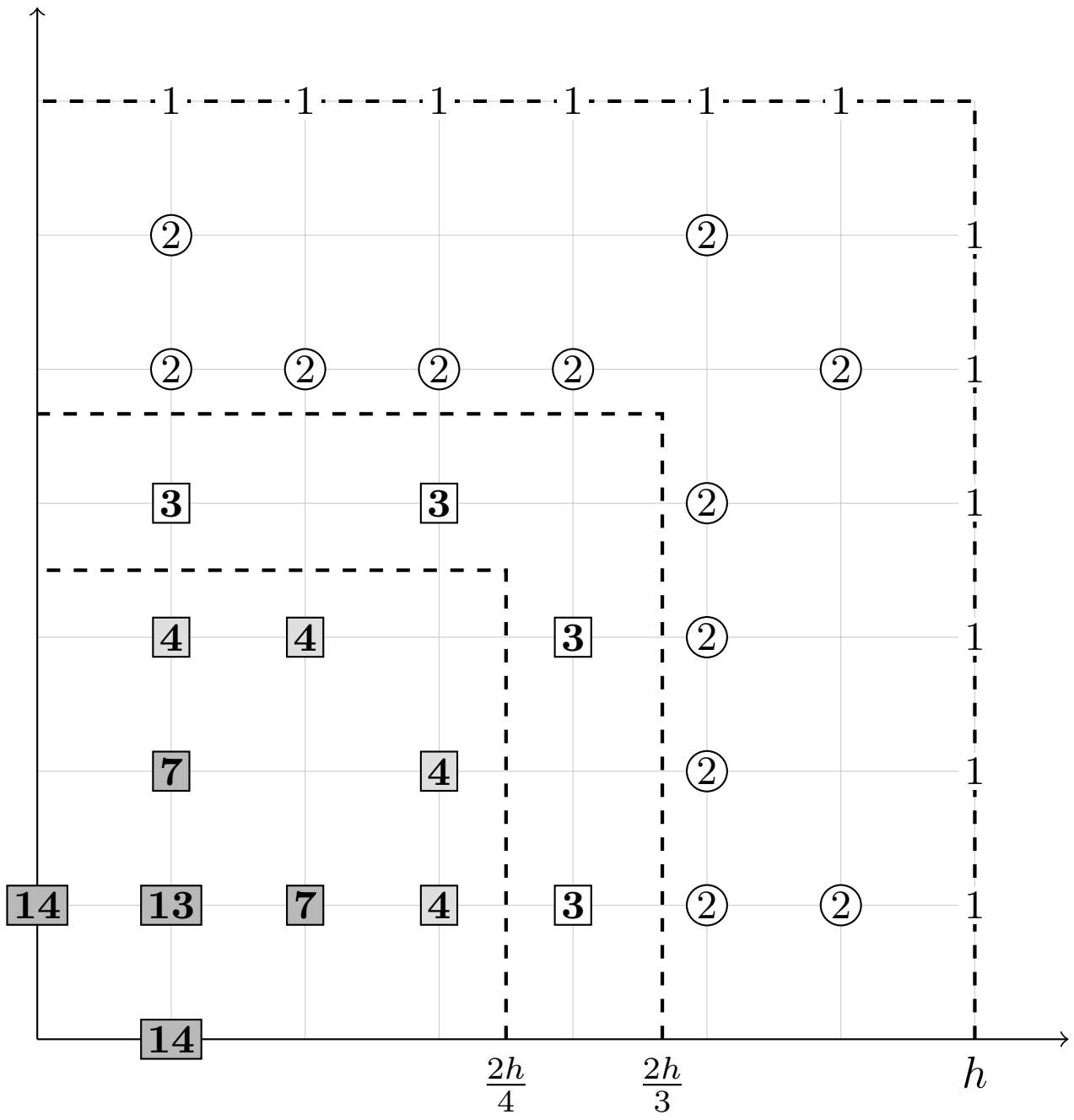
	
	\subsection{Questions}
	
	\begin{question}
		Theorem~\ref{thm:F}(b) relies on \cite{BGZ}, hence on the distribution of inverses modulo $q$ in short
		intervals. Is there an elementary proof? What is the true order of the error term for a general norm, for
		instance for the Euclidean norm?
	\end{question}
	
	\begin{question}
		For fixed $0<q<1$, Yang proves that the density $\delta_k(\Sigma)$ of fixed points of index at least $k$ is
		bounded below with high probability \cite[Theorem~1.3]{Yang}. A singular point of $X(\Sigma)$ arises from a
		maximal run of removed rays, and its index is a continuant in the indices $\ind_h$ of the rays of the run. Since
		the joint distribution of consecutive indices is governed by the map $T$ of Remark~\ref{rem:BCZ} (compare the
		correlation results of \cite{BGZ}), one expects that $\delta_k(\Sigma)$ converges in probability to an explicit
		function of $q$, given by a series in $q$ whose coefficients are areas of polygons in the Farey triangle.
		Determine this limit.
	\end{question}
	
	\begin{question}
		The identity $\abs{S_1(h)}=\abs{S_{\ge3}(h)}$ of Theorem~\ref{thm:B}(d) was proved by induction along the tower of
		blow-ups $X(\Sigma_h)\to X(\Sigma_{h-1})$. Is there a direct bijective proof, or a geometric explanation? Do
		similar exact identities hold for $\Sigma_h^{\norm\cdot}$ and other norms?
	\end{question}
	
	\begin{question}
		As asked in \cite[\S6.1]{Yang}: is there a natural higher-dimensional analogue of $\Sigma_h$ and of
		Conjecture~\ref{conj:1}?
	\end{question}
	
\newcommand{\doi}[1]{\href{https://doi.org/#1}{\nolinkurl{DOI:#1}}}
\newcommand{\arxiv}[1]{\href{https://arxiv.org/abs/#1}{\nolinkurl{arXiv:#1}}}

\end{document}